\documentclass[10pt,reqno]{amsart}
\usepackage{amsmath, amssymb, amsthm}
\usepackage{stmaryrd}
\usepackage[colorlinks=true,allcolors=blue,backref=page]{hyperref}
\usepackage[noabbrev,capitalize,nameinlink]{cleveref}
\usepackage{color}
\renewcommand{\Bbb}{\mathbb}
\usepackage{mathrsfs}
\usepackage{mathtools}

\crefname{equation}{}{}
\usepackage{fullpage}
\usepackage[noadjust]{cite}
\usepackage{graphics}
\usepackage{pifont}
\usepackage{tikz}
\usepackage{bbm}
\usepackage[T1]{fontenc}
\DeclareMathOperator*{\argmax}{arg\,max}

\usetikzlibrary{arrows.meta}

\usepackage{environ}
\usepackage{framed}
\usepackage{url}
\usepackage[linesnumbered,ruled,vlined]{algorithm2e}
\usepackage[noend]{algpseudocode}
\usepackage[labelfont=bf]{caption}
\usepackage{cite}
\usepackage{framed}
\usepackage[framemethod=tikz]{mdframed}
\usepackage{appendix}
\usepackage{graphicx}
\usepackage[textsize=tiny]{todonotes}
\usepackage{tcolorbox}
\usepackage{enumerate}
\usepackage[shortlabels]{enumitem}
\allowdisplaybreaks[1]

\apptocmd{\sloppy}{\hbadness 10000\relax}{}{} % magic BibTeX spacing fix

\crefname{algocf}{Algorithm}{Algorithms}

\crefname{equation}{}{} %remove ``Equation''
\crefname{conjecture}{Conjecture}{Conjectures} %add ``Conjecture''
\AtBeginEnvironment{appendices}{\crefalias{section}{appendix}} %appendices

\crefformat{enumi}{#2#1#3}
\crefrangeformat{enumi}{#3#1#4 to~#5#2#6}
\crefmultiformat{enumi}{#2#1#3}%
{ and~#2#1#3}{, #2#1#3}{ and~#2#1#3}

\usepackage[color,final]{showkeys} %add in 'final' into parameter to remove showkeys

\colorlet{refkey}{orange!20}
\colorlet{labelkey}{blue!30}

\crefname{algocf}{Algorithm}{Algorithms}

\numberwithin{equation}{section}
\newtheorem{theorem}{Theorem}[section]
\newtheorem{proposition}[theorem]{Proposition}
\newtheorem{lemma}[theorem]{Lemma}

\crefname{claim}{Claim}{Claims}

\newtheorem{conjecture}[theorem]{Conjecture}
\newtheorem*{question*}{Question}

\theoremstyle{definition}
\newtheorem{definition}[theorem]{Definition}

\newtheorem*{definition*}{Definition}

\theoremstyle{remark}
\newtheorem{remark}[theorem]{Remark}

\allowdisplaybreaks

\title{Optimal Concentration for the Directed Landscape}

\author[A1]{Zoe Himwich}
\address{Department of Statistics, University of California, Berkeley, Berkeley, CA 94705}
\email{himwich@berkeley.edu}

\begin{document}
\begin{abstract}
    A joint work of the author and Shalin Parekh [Himwich-Parekh '24], along the way to a proof that the directed landscape is a black noise, established a bound on the variance of the conditional expectation of certain polynomials of the directed landscape conditioned on a temporal strip of the $\sigma$-algebra. The question of the optimal exponent involved in this bound remained open. We prove a bound with exponent $4/3$ and show that it is sharp.  
\end{abstract}
\maketitle
\setcounter{tocdepth}{1}{
  \hypersetup{linkcolor=black}
  \tableofcontents
}

\section{Introduction}

The directed landscape $\mathcal{L}$ (see \cref{d:dl}) is one of the central objects in the Kardar-Parisi-Zhang (KPZ) universality class.  It is a $C(\mathbb{R}^{4}_{\uparrow})$-valued random variable, where $\mathbb{R}^{4}_{\uparrow}:=\{(s,x;t,y)\in\mathbb{R}^{4}|s<t\}$. The directed landscape is expected to arise as the universal scaling limit of a broad class of last passage percolation models, encoding the joint law of limiting last passage values between temporally ordered pairs of space-time points. It was originally constructed by Dauvergne, Ortmann and Vir\'ag \cite{dov} as the scaling limit of Brownian last passage percolation, and subsequent works have demonstrated the convergence of many other KPZ models to this universal limit (see \cite{dv2, W23, aggarwal2024scaling,dauvergne2024characterization} and many others). 

One of the main motivations for the present paper is the work of Himwich and Parekh \cite{HP24}, who studied the directed landscape as a noise in the temporal direction using the framework of Tsirelson \cite{Tsir}. In this paper, we study how much the randomness of the directed landscape on a short time strip contributes to the variance of a last passage value. To make this question precise, consider $X=\mathcal{L}(0,0;1,0)$ and fix $0<a<b<1$. We ask the following two closely related questions:
\begin{enumerate}
    \item How much of the variance of $X$ is accounted for by observing the directed landscape over $(a,b)\times\mathbb{R}$?\vspace{0.3cm}
    \item How much does $X$ change when we independently resample the directed landscape on the time strip $(a,b)\times\mathbb{R}$? We use $\frac{1}{2}\mathbb{E}[(X-X')^2]$ to measure the effect of resampling (here $X'$ denotes the resampled copy of $X$).
\end{enumerate} 
For a standard Brownian motion $B$, the analogous questions, with $X=B(1)$, both questions have answer $b-a$.  As we will discuss later (\cref{s:defs}), $B(1)$ is one example of a larger class of random variables (\textit{linear} random variables) for which the answers to these two questions will always coincide. For the directed landscape, we establish sharp bounds on both quantities (\cref{thm:variance}). The answers to Questions $(1)$ and $(2)$ are of orders $(b-a)^{4/3}$ and $(b-a)^{2/3}$, respectively.

Question $(1)$ arose naturally in work of Himwich and Parekh \cite{HP24}, where they proved that the directed landscape, viewed as a noise in the temporal direction, is a black noise in the sense of Tsirelson and Vershik \cite{TV}. This means that the first chaos of the directed landscape is trivial; there is no nonzero square-integrable functional whose conditional expectations satisfy the linearity condition \eqref{e:lin}. Later work of Ganguly, Ginsburg, and Himwich \cite[Theorem 1.9]{GGH26} showed that the directed landscape is a two-dimensional black noise. Other examples of two-dimensional black noises include scaling limits of critical planar percolation \cite[Corollary 1.20]{SS11} and the Brownian web \cite[Theorem 1.1]{EF16}.

Himwich and Parekh's proof relies on a criterion, due to Tsirelson \cite[Corollary 7a3(c)]{Tsi04}, which implies that a noise is a black noise, see also \cite[Proposition 2.1]{HP24}. This criterion states that a noise is black if, and only if, for every $X\in L^2(\Omega)$,
\begin{align*}
    \lim_{k\to\infty}\sum_{i=1}^{2^k}\mathrm{Var}\left(\mathbb E\left[X|\mathcal F_{(i-1)2^{-k},i2^{-k}}\right]\right)=0.
\end{align*}
It is sufficient to verify this condition on a dense linear subspace of $L^2(\Omega)$. For any linear random variable $X$, additivity and independence imply that the sum involved in the criterion is equal to $\mathrm{Var}(X)$. Thus, if the sum tends to zero as the mesh size shrinks, this implies $\mathrm{Var}(X)=0$, which, since linear random variables are centered, implies that $X=0$ almost surely.

Le Jan and Raimond \cite[Section 2]{lejan} used a similar criterion to establish the blackness of the noise generated by Brownian sticky flows. Gu and Tsai \cite[Theorem 1.1]{GT25} used the same criterion to establish that the critical two-dimensional stochastic heat flow is a black noise.  Himwich and Parekh \cite[Proposition 2.5 and Corollary 2.6]{HP24} used this criterion to show that, to establish blackness of the directed landscape, it suffices to prove that, for some $\rho>0$ and every $n\in\mathbb{N}$ and $\vec x,\vec y\in\mathbb{R}^n$,
\begin{align}\label{e:vareq}
    \mathrm{Var}\left(\mathbb{E}\left[\prod_{j=1}^{n}\mathcal{L}(0,x_j;1,y_j)\bigg|\mathcal{F}_{a,b}^{\mathrm{DL}}\right]\right)
    \leq C(b-a)^{1+\rho},
\end{align}
uniformly over $\eta\leq a<b\leq1-\eta$ for each $\eta\in(0,1/2)$, where $C=C(\eta,n,\vec x,\vec y)$. In this expression, $\mathcal{F}_{a,b}^{\mathrm{DL}}$ denotes the
$\sigma$-algebra generated by the directed landscape
on the time strip $(a,b)\times\mathbb{R}$
(see \cref{d:dirlprob}). Himwich and Parekh \cite[Theorem 6.7]{HP24} proved this bound for every $\rho<1/15$. In this paper, we establish the bound for $\rho=1/3$ and show that this exponent is sharp.

Question $(2)$ was motivated in part by the work of Ganguly, Ginsburg and Himwich \cite[Theorem 5.2 and Proposition 7.19]{GGH26}, who studied the effect of resampling the randomness on a strip which is thin in the spatial direction.

Both questions are closely related to the study of noise sensitivity and disorder chaos. This topic is studied for models in the KPZ universality class and last passage percolation (in works such as \cite{GH20,AHT26,bhatia2026geodesic,bhatia2026non}). In all of these works, perturbations of the noise act throughout the environment. In our setting, and that of \cite{HP24,GGH26}, we study the influence of the noise in a region.

\subsection{Definitions and Setup}\label{s:defs}
We briefly recall the notion of a noise in the sense of Tsirelson, referring the reader to \cite{Tsir} and \cite[Definition 1.3]{HP24} for the formal definition. The structure of a noise includes a probability space $(\Omega,\mathcal{F},\mathbb{P})$ equipped with a family of sub-$\sigma$-algebras $(\mathcal{F}_{s,t})_{s<t}$, where $\mathcal{F}_{s,t}$ represents the randomness of the noise on the time interval $(s,t)$. The properties of particular relevance to us are that, for every $s<t<u$, the $\sigma$-algebras $\mathcal{F}_{s,t}$ and $\mathcal{F}_{t,u}$ are independent and $\mathcal{F}_{s,t}\vee\mathcal{F}_{t,u}=\mathcal{F}_{s,u}.$ 

A random variable $X\in L^{2}(\Omega,\mathcal{F},\mathbb{P})$ is called \emph{linear} with respect to a noise, if for all $s<t<u$, it almost surely holds that
\begin{align}\label{e:lin}
    \mathbb{E}[X|\mathcal{F}_{s,u}]=\mathbb{E}[X|\mathcal{F}_{s,t}] +\mathbb{E}[X|\mathcal{F}_{t,u}].
\end{align}
A noise is called \emph{black} (see \cite[Definition 1.4]{HP24}) if the only linear random variable is $0$.

In order to precisely state the main result, we begin by recalling the definition of the directed landscape and its canonical probability space.

\begin{definition}\label{d:dl} 
    The directed landscape is a $C(\Bbb R^{4}_\uparrow)$-valued random variable $\mathcal{L}$ such that
\begin{enumerate}
    \item $\mathcal{L}(s_{j},\cdot;t_{j},\cdot)$ are independent if $(s_{j},t_{j}]$ are disjoint intervals.

    \item $\mathcal{L}(s,\cdot;t,\cdot) \circ \mathcal{L}(t,\cdot;u,\cdot) = \mathcal{L}(s,\cdot;u,\cdot) $ for all $s<t<u$ where the ``metric composition" is defined for two functions $f,g:\mathbb{R}^{2}\to \mathbb{R}$ as $$(f\circ g)(x,z) = \sup_{y\in \mathbb{R}} f(x,y)+g(y,z).$$

    \item For all $s<t$, $\mathcal{L}(s,\cdot;t,\cdot)$ has the same law as $R_{t-s}\mathcal{L}(0,\cdot;1,\cdot)$ where $R_\epsilon f(x,y) := \epsilon^{1/3} f(\epsilon^{-2/3}x,\epsilon^{-2/3} y).$

    \item $\mathcal{L}(0,\cdot;1,\cdot)$ is distributed as the Airy Sheet.
\end{enumerate}
\end{definition}
Dauvergne, Ortmann and Vir\'ag \cite[Theorem 10.9]{dov} established the existence and uniqueness in law of the directed landscape.  
\begin{definition}\label{d:dirlprob}
We define the canonical probability space $(\Omega^{\mathrm{DL}},\mathcal{F}^{\mathrm{DL}}, \mathbb{P}^{\mathrm{DL}})$, where $\mathbb{P}^{\mathrm{DL}}$ denotes the law of the directed landscape. Here, $\Omega^{\mathrm{DL}}=C(\mathbb{R}^{4}_\uparrow)$, and $\mathcal{F}^{\mathrm{DL}}$ is the Borel $\sigma$-algebra induced by the topology of uniform convergence on compact sets. The canonical process on this space is the identity map $\mathcal{L}:C(\mathbb{R}^{4}_\uparrow)\to C(\mathbb{R}^{4}_\uparrow)$.   By continuity, $\mathcal{F}^{\mathrm{DL}}$ is generated by the family of $\sigma$-algebras 
\begin{align*}
    \mathcal{F}^{\mathrm{DL}}_{s,t}:=\sigma\left(\mathcal{L}(a,x;b,y):s\leq a<b\leq t, x,y\in\mathbb{R}\right), & & -\infty<s<t<\infty.
\end{align*}
\end{definition}
Throughout the article, we understand equalities between $\sigma$-algebras to be modulo $\mathbb{P}^{\mathrm{DL}}$-null sets.

The independent increments and metric composition properties imply that for $s<t<u$, $\mathcal{F}^{\mathrm{DL}}_{s,t}$ and $\mathcal{F}^{\mathrm{DL}}_{t,u}$ are independent and  $\mathcal{F}^{\mathrm{DL}}_{s,u}=\mathcal{F}^{\mathrm{DL}}_{s,t}\vee\mathcal{F}^{\mathrm{DL}}_{t,u}.$ The $\mathcal{F}_{s,t}^{\mathrm{DL}}$ are also stationary under time translations. Together, this shows that the directed landscape has the structure of a noise \cite[Lemma 1.9]{HP24}. Himwich and Parekh \cite[Theorem 1.10]{HP24} established that this noise is a black noise. Ganguly, Ginsburg and Himwich \cite[Theorem 1.9]{GGH26} established the corresponding result for the two-dimensional noise indexed by space-time rectangles, resolving a conjecture of Vir\'ag recorded in \cite[Conjecture 1.17]{HP24}.

\subsection{Result}
From the law of total variance and the definition of a linear random variable, we deduce that for any linear random variable $X\in L^{2}(\mathcal{F}_{0,1}^{\mathrm{DL}})$ and $0<a<b<1,$
\begin{align*}
    \mathrm{Var}\left(\mathbb{E}\left[X|\mathcal{F}^{\mathrm{DL}}_{a,b}\right]\right) = \mathbb{E}\left[\mathrm{Var}\left(X|\mathcal{F}_{0,a}^{\mathrm{DL}}\vee \mathcal{F}_{b,1}^{\mathrm{DL}}\right)\right]
\end{align*}
In general, for any $X\in L^{2}(\mathcal{F}_{0,1}^{\mathrm{DL}}),$ independence of $\mathcal{F}_{a,b}^{\mathrm{DL}}$ and $\mathcal{F}_{0,a}^{\mathrm{DL}}\vee \mathcal{F}_{b,1}^{\mathrm{DL}}$ in combination with Jensen's inequality for conditional expectation imply that 
\begin{align}\label{e:111}
    \mathrm{Var}\left(\mathbb{E}\left[X|\mathcal{F}_{a,b}^{\mathrm{DL}}\right]\right)    \leq \mathbb{E}\left[\mathrm{Var}\left(X|\mathcal{F}_{0,a}^{\mathrm{DL}}\vee \mathcal{F}_{b,1}^{\mathrm{DL}}\right)\right].
\end{align}
For $n\in\mathbb{N}$ and $\vec x=(x_{1},\ldots,x_n),\vec y=(y_{1},\ldots,y_n)\in\mathbb{R}^{n}$, we will define 
\begin{align}\label{e:observable}
    F(\vec x,\vec y):=
    \prod_{j=1}^{n}\mathcal{L}(0,x_{j};1,y_{j}).
\end{align} 
With this notation in hand, we can state our result.
\begin{theorem}
\label{thm:variance}
For every $\eta\in(0,1/2)$, $n\in\mathbb{N}$, and $\vec x,\vec y\in\mathbb{R}^{n}$, there is a finite constant $C=C(\eta,n,\vec x,\vec y)$ such that, uniformly over $\eta\leq a<b\leq1-\eta$,
\begin{align}\label{e:timestrip}
 \mathrm{Var}\left(\mathbb{E}\left[F(\vec x,\vec y)\big|\mathcal{F}^{\mathrm{DL}}_{a,b}\right]\right)\leq C(b-a)^{4/3},
\end{align} and 
\begin{align}\label{e:spacestrip}
    \mathbb{E}\left[\mathrm{Var}\left(F(\vec x,\vec y) \big| \mathcal{F}_{0,a }^{\mathrm{DL}}\vee \mathcal{F}_{b,1 }^{\mathrm{DL}}\right)\right] \leq C(b-a)^{2/3}.
\end{align} Furthermore, both exponents are sharp, and, in particular, for $F(0,0)=\mathcal{L}(0,0;1,0)$, 
\begin{align}
   \mathrm{Var}\left(\mathbb{E}[F(0,0)\big|\mathcal{F}^{\mathrm{DL}}_{a,b }]\right) & \asymp_\eta (b-a)^{4/3}, \label{e:lower1}
\end{align}
and 
\begin{align}
\mathbb{E}\left[\mathrm{Var}\left(F(0,0)\big|\mathcal{F}^{\mathrm{DL}}_{0,a }\vee\mathcal{F}^{\mathrm{DL}}_{b,1 }\right)\right] & \asymp_\eta (b-a)^{2/3}. \label{e:lower2}
\end{align} In fact, \eqref{e:lower2} holds more generally with $F(0,0)$ replaced by $F(\vec x,\vec y)$.
\end{theorem} 
\begin{remark}
    By spatial and skew stationarity of the directed landscape \cite[Lemma 10.2]{dov}, \eqref{e:lower1} holds more generally with $F(0,0)$ replaced by $F(x,y)$ for arbitrary $x,y\in\mathbb{R}$.
\end{remark}
\begin{conjecture}
    The estimate \eqref{e:lower1} holds more generally with $F(0,0)$ replaced by $F(\vec x,\vec y)$, with implicit constants depending on $\eta,n,\vec x,\vec y$.
\end{conjecture}
The two sides of \eqref{e:111} quantify the contribution of the randomness on the strip to the variance of $X$. The left-hand side measures the variance explained by observing the strip alone, while the right-hand side is equal to $\frac12\mathbb{E}[(X-X')^2]$, where $X'$ is obtained by independently resampling the directed landscape on the strip, as in Question $(2)$.

Combining the upper and lower bounds of \cref{thm:variance}, we see that, for a single passage value, the ratio of these quantities is of order $(b-a)^{2/3},$ uniformly over $\eta\leq a<b\leq1-\eta$ for each fixed $\eta\in(0,1/2)$. The intuition behind this distinction is that resampling the strip may increase the last passage value for some exterior profiles and decrease it for others. In \eqref{e:timestrip} and \eqref{e:lower1}, we average over the exterior profiles before computing the variance, allowing these changes to cancel. In \eqref{e:spacestrip} and \eqref{e:lower2}, we compute the variance for each fixed pair of exterior profiles and then average over the profiles, so no such cancellation occurs.

\subsection{Heuristics and proof strategy}\label{s:heur}
In this subsection, we will explain heuristics for the exponents in \eqref{e:timestrip}, \eqref{e:spacestrip}, \eqref{e:lower1}, \eqref{e:lower2}, and then we will briefly explain the structure of the proofs of these results in \cref{s:p1} and \cref{s:lower}. 

In these explanations, for the sake of brevity and clarity, we only consider a random variable of the form  $X=\mathcal{L}(0,0;1,0)=F(0,0)$. We fix $\eta\in(0,1/2)$ and $\eta\leq a<b\leq 1-\eta$, and we define the notation $\varepsilon=b-a$. We also define 
\begin{align*}
    f(z):=\mathcal{L}(0,0;a,z), & & 
    g(z):=\mathcal{L}(b,z;1,0).
\end{align*}
In this notation, $X=\sup_{z,z'\in\mathbb{R}}\left\{f(z)+\mathcal{L}(a,z;b,z')+g(z')\right\}.$ In the proof, we will compare $X$ to $M:=\sup_{z\in\mathbb{R}}\{f(z)+g(z)\},$ a similar quantity which does not depend on the landscape between times $a$ and $b$.

We begin with the heuristic for \eqref{e:spacestrip}. Since $M$ is $(\mathcal{F}_{0,a}^{\mathrm{DL}}\vee\mathcal{F}_{b,1}^{\mathrm{DL}})$-measurable, we reduce to considering the fluctuations of $X-M$. In order to compare $X$ to $M$, it is also helpful to note that in the definition of $M$, we required the entry and exit points of the strip $(a,b)\times \mathbb{R}$ to have the same spatial coordinate. The transversal fluctuations of the geodesic across the strip are of order $\varepsilon^{2/3}$ and the last passage value between these times fluctuates on the scale $\varepsilon^{1/3}$, see \cite[Theorems 1.1 and 1.2]{dsv22}. Since $f$ and $g$ are locally Brownian (see results in \cite{CH,CHH,DV21,duncan2}), a change in argument of order $\varepsilon^{2/3}$ should induce a change in value of order $\varepsilon^{1/3}$. We would therefore expect that removing or independently resampling the strip changes $X$ by a quantity of order $\varepsilon^{1/3}$. This is an intuitive justification for the exponent $2/3$ in \eqref{e:spacestrip}.

To understand the exponent $4/3$ in \eqref{e:timestrip}, we introduce the notation $Z:=\argmax_{z\in\mathbb{R}}(f(z)+g(z))$. Since $M$ is independent of $\mathcal{F}_{a,b}^{\mathrm{DL}}$,  $\mathrm{Var}(\mathbb{E}[X|\mathcal{F}_{a,b}^{\mathrm{DL}}] ) = \mathrm{Var} (\mathbb{E}[X-M|\mathcal{F}_{a,b}^{\mathrm{DL}}] ).$ We partition the strip spatially into boxes of width $\varepsilon^{2/3}$ corresponding to the scale of the transversal fluctuations over the strip. For fixed $f,g$, $X-M$ should typically depend only on the landscape relatively near to the box which contains $Z$. By conditioning on $\mathcal{F}_{a,b}^{\mathrm{DL}}$, we are essentially averaging over $f,g$. Since $Z$ fluctuates on a spatial scale of order one, approximately $\varepsilon^{-2/3}$ boxes of this scale carry the majority of the probability mass for its location. Due to the previously mentioned Brownian comparison results, we expect the probability that $Z$ lies in any of these boxes to be at most $C\varepsilon^{2/3}$. By this heuristic, we can think of the conditional expectation of $X-M$ as a weighted average of contributions from these boxes, each with variance of order $\varepsilon^{2/3}$. Due to spatial mixing results for the directed landscape, for instance \cite[Theorem 3.4]{HP24}, we expect the contributions from these boxes to be approximately independent. Putting everything together, this heuristic suggests 
\begin{align*}
    \mathrm{Var}\left(\mathbb{E}[X|\mathcal{F}_{a,b}^{\mathrm{DL}}]\right)\asymp\underbrace{\varepsilon^{-2/3}}_{\text{number of boxes}}\cdot\underbrace{(\varepsilon^{2/3})^2}_{\text{squared weight}} \cdot\underbrace{\varepsilon^{2/3}}_{\text{variance per box}} =\varepsilon^{4/3}.
\end{align*}

Next, we outline the proof of \cref{thm:variance}, which will be proved in \cref{s:p1} (upper bounds) and \cref{s:lower} (lower bounds).

To prove \eqref{e:spacestrip}, we first reduce to studying $X-M$, as discussed in the heuristic. It will suffice to show $\mathbb{E}[(X-M)^2]\leq C\varepsilon^{2/3}$. To control the lower tail of $X-M$, we use the inequality $X-M\geq\mathcal{L}(a,Z;b,Z)$. Scaling and spatial stationarity imply that $\mathcal{L}(a,Z;b,Z)$ has the same distribution as $\varepsilon^{1/3}\mathcal{L}(0,0;1,0)$. To study the upper tail of $X-M$, we use the notation $\pi$ for the geodesic between $(0,0)$ and $(1,0)$, and note that, since $M\geq f(\pi(a))+g(\pi(a))$,
\begin{align*}
    X-M \leq \mathcal{L}(a,\pi(a);b,\pi(b)) +g(\pi(b))-g(\pi(a)).
\end{align*}
We use \cite[Theorem 1.2]{dsv22} to bound the first term and we use \cref{l:profileincrement} to bound the second. 

To prove \eqref{e:timestrip}, we start by rewriting the variance as an integral over two independent pairs of exterior profiles \eqref{e:covrep}, with integrand given by the conditional covariance of the corresponding last passage values. As explained in the heuristic, we may reduce to considering $X-M$. 

We define a ``localized'' version of $X-M$ by restricting the supremum in the definition of $X$ to pairs $z,z'$ which satisfy $M-f(z)-g(z)\leq s\varepsilon^{1/3}$ and $|z-z'|\leq s\varepsilon^{2/3}.$ We prove two lemmas which show that we can replace $X-M$ by its localized version in our calculations up to a controllable error (\cref{l:localization,l:dif}). The proof of \cref{l:dif} (and other arguments in the section) also uses moment bounds, which we prove in \cref{l:moments}. In \cref{l:spatialmixing}, we use the spatial mixing estimate of \cite[Theorem 3.4]{HP24} to prove a mixing estimate for the localized variables. Finally, in \cref{l:cov1}, we combine these results to obtain the desired covariance bound for the localized variables, which finishes the proof.

Both lower bounds use positive association of the directed landscape (\cref{l:positiveassociation}), which we prove for completeness, following an argument of Basu and Bhattacharjee \cite[Remark 2]{BB24}.

To prove the lower bound \eqref{e:lower2}, using moment estimates (\cref{l:moments}), we show that, for some $K>0$, the event that $\mathbb{E}[X|f,g]\leq M+K\varepsilon^{1/3}$ has probability bounded away from zero. On this event, we can show that 
\begin{align*}
    \mathrm{Var}(X|f,g) &\geq \varepsilon^{2/3} \mathbb{P}\left(X-\mathbb{E}[X| f,g]\geq\varepsilon^{1/3}\big|f,g\right)>c_{K}\varepsilon^{2/3},
\end{align*} for some $c_{K}>0$. We are then able to finish the proof by taking expectation over the $f,g.$

To prove the lower bound in \eqref{e:lower1}, we restrict our attention to exterior profiles for which $\mathbb{E}[|X-M|\mid f,g]\leq K\varepsilon^{1/3}$ for some sufficiently large constant $K>0$. We also restrict $Z$ to a fixed compact interval. We show that the probability that those events hold jointly is bounded away from $0$. 

Next, we partition the interval to which we restricted $Z$ into disjoint subintervals of length of order $\varepsilon^{2/3}$. Let $A_J$ denote the event that $Z\in J$ and $\mathbb{E}[|X-M|\mid f,g]\leq K\varepsilon^{1/3}$. We decompose $\mathbb{E}[X-M\mid\mathcal{F}_{a,b}^{\mathrm{DL}}]$ over the events $A_J$. For any such interval $J$, if $Z\in J$, $X-M\geq\mathcal{L}(a,Z;b,Z)\geq\inf_{z\in J}\mathcal{L}(a,z;b,z).$ We show that this is bounded below by $(K+1)\varepsilon^{1/3}$ with positive probability. Using this estimate, we show that
\begin{align*}
    \mathrm{Var}\left(\mathbb{E}[(X-M)\mathbf 1_{A_J}|\mathcal{F}_{a,b}^{\mathrm{DL}}]\right)\geq c\varepsilon^{2/3}\mathbb{P}(A_J)^2.
\end{align*}
Applying positive association (\cref{l:positiveassociation}) with the preceding observations and summing over $J$ implies $\mathrm{Var}(\mathbb{E}[X|\mathcal{F}_{a,b}^{\mathrm{DL}}] ) \geq c'\varepsilon^{4/3}.$

\subsection{Organization of the paper}
In \cref{s:p1}, we prove the upper bounds in \cref{thm:variance}, following the approach explained in \cref{s:heur}. In \cref{s:lower}, we establish the matching lower bounds, also following the approach outlined in \cref{s:heur}. In \cref{a:opt}, we state and prove a strengthened version of \cite[Proposition 6.3]{HP24}, which, when substituted into the proof of \cite[Theorem 6.7]{HP24}, almost yields the optimal bound from \eqref{e:timestrip}. In \cref{a:technical}, we prove \cref{l:profileincrement}, which is used in the proof of \cref{l:localization}. 

\subsection{AI Disclosure} A large language model was used for literature search in later stages of the project and to proofread a final draft. 

\subsection{Acknowledgements} The author thanks Shirshendu Ganguly for sharing the heuristic argument for \eqref{e:timestrip}, which inspired much of the argument in \cref{s:p1}, and for motivating comments and helpful discussions. The author thanks Shalin Parekh for additional discussions and for introducing her to this topic. This project was supported by NSF MSPRF 2503374. 

\section{Proof of the upper bounds}\label{s:p1}
In this section, we prove the upper bounds which appear in \cref{thm:variance}, \eqref{e:timestrip} and \eqref{e:spacestrip}. Throughout the section, we fix $\eta\in(0,1/2)$, $n\in\mathbb{N}$, and $\vec x,\vec y\in\mathbb{R}^{n}$. We write $\varepsilon:=b-a$ and assume that $\eta\leq a<b\leq1-\eta$.

We start by comparing each of the $\mathcal{L}(0,x_i;1,y_i)$ factors with $\sup_{z\in\mathbb{R}}(\mathcal{L}(0,x_i;a,z)+\mathcal{L}(b,z;1,y_i) ),$ an approximation which doesn't involve the temporal strip. The latter expressions are measurable with respect to the landscape outside the temporal strip. Consequently, subtracting the product of such terms from $F(\vec x,\vec y)$ only changes the conditional expectation in \eqref{e:timestrip} by a deterministic constant, and does not affect the variance at all.

In \cref{ss:locdef}, we introduce a localization procedure which restricts the admissible locations where a path enters and exits the temporal strip to spatial regions determined by the landscape outside the temporal strip. We also establish a few estimates (\cref{l:localization,l:moments,l:dif}) which allow us to conclude that we can replace the original variables by their localized counterparts at the cost of a small, bounded error. In \cref{ss:covloc}, we use \cite[Theorem 3.4]{HP24} to establish a spatial mixing result for the localized variables (\cref{l:spatialmixing}). We use this to establish a covariance bound for the localized variables (\cref{l:cov1}). In the final subsection, we  combine the estimates of the preceding subsections to prove the upper bounds in \cref{thm:variance}.

We begin by introducing helpful notation,
\begin{align*}
        f_{i}^{a}(z):= \mathcal{L}(0,x_{i};a,z), & & g_{i}^{b}(z):=\mathcal{L}(b,z;1,y_{i}),
\end{align*} for $i\in\llbracket n\rrbracket$. We will use $\nu_{a}$ to denote the law of $\{f_{i}^{a}\}_{i=1}^{n}$ and $\mu_{b}$ to likewise denote the law of $\{g_{i}^{b}\}_{i=1}^{n}$. 
    
Throughout this section, we will sometimes suppress the dependence of the exterior profiles on $a$ and $b$. By a slight abuse of notation, we will also use $f_{i},g_{i}$ as arguments when integrating with respect to laws $\nu_{a}$ and $\mu_{b}$. We will use the notation $\mathbb{E}_{a,b}$, $\mathrm{Var}_{a,b}$, and $\mathrm{Cov}_{a,b}$ for expectation, variance, and covariance with respect to the law of the directed landscape on the temporal strip $(a,b)\times\mathbb{R}$, with the exterior data fixed. We will use $(\vec u,\vec v)$ to denote an independent copy of $(\vec f,\vec g)$. We begin by simplifying the variance expression, noting that
\begin{multline}\label{e:covrep}
        \mathrm{Var}\left(\mathbb{E}\left[\prod_{i=1}^{n}\mathcal{L}(0,x_{i};1,y_{i})\bigg|\mathcal{F}_{a,b}^{\mathrm{DL}}\right] \right) 
        \\ = \int_{(C(\mathbb{R})^{n})^{4}}\mathrm{Cov}_{a,b}\left(\prod_{i=1}^{n}\left(f_{i}\circ \mathcal{L}(a,\cdot;b,\cdot)\circ g_{i}\right),\prod_{j=1}^{n}\left(u_{j}\circ \mathcal{L}(a,\cdot;b,\cdot)\circ v_{j}\right)\right)\nu_{a}^{\otimes 2}(d\vec f,d\vec u)\mu_{b}^{\otimes 2}(d\vec g,d\vec v).
\end{multline} This follows from Fubini's theorem applied in conjunction with a few properties of the directed landscape, namely the metric composition property and the independence over disjoint time intervals.   
    
In the next subsections, we will compare the expressions $f_{i}\circ \mathcal{L}(a,\cdot;b,\cdot)\circ g_{i}$ and $u_{j}\circ \mathcal{L}(a,\cdot;b,\cdot)\circ v_{j}$ with a quantity which represents the maximum outside of the temporal strip. Next, we introduce some helpful notation for these expressions.
\begin{align*}
        M_{i}:=\sup_{z\in\mathbb{R}}\left(f_{i}(z)+g_{i}(z)\right) & & N_{i}:=\sup_{z\in\mathbb{R}}\left(u_{i}(z)+v_{i}(z)\right)
        \\ X_{i} := f_{i}\circ \mathcal{L}(a,\cdot;b,\cdot)\circ g_{i} - M_{i} & & Y_{i} := u_{i}\circ \mathcal{L}(a,\cdot;b,\cdot)\circ v_{i} - N_{i}
\end{align*}
This decomposition is similar to the Taylor expansion employed in \cite[ Equations (6.3)--(6.4)]{HP24}.

\subsection{Introducing Localized Variables}\label{ss:locdef}
We would like to apply spatial mixing estimates for the directed landscape such as \cite[Theorem 3.4]{HP24} to study the covariance in the integrand of \eqref{e:covrep}. Although the randomness on the temporal strip can affect the locations of $\argmax_{z,z'\in\mathbb{R}}\left(f_{i}(z)+ \mathcal{L}(a,z;b,z')+ g_{i}(z')\right)$ and $\argmax_{z,z'\in\mathbb{R}}\left(u_{j}(z)+ \mathcal{L}(a,z;b,z')+ v_{j}(z')\right)$, we will be able to identify a collection of candidate regions for the maximizers by studying $z$ which are near-maximizers of $f_{i}(z)+g_{i}(z)$ and $u_{j}(z)+v_{j}(z)$. 

We introduce approximate versions of $X_{i}$ and $Y_{j}$,  by restricting the sets of admissible points in their respective definitions. For $s\geq 1$, we define
    \begin{align*}
        X_{i}^{\mathrm{loc}}(s) := \sup_{\substack{z,z'\in\mathbb{R} 
        \\ M_{i}-f_{i}(z)-g_{i}(z)\leq s\varepsilon^{1/3} 
        \\ |z-z'|\leq s\varepsilon^{2/3}}} \left(f_{i}(z)+\mathcal{L}(a,z;b,z')+g_{i}(z')\right)  - M_{i}. 
    \end{align*}
The two restrictions in the definition of $X_{i}^{\mathrm{loc}}(s)$ are motivated by the KPZ scaling. The second restriction ($|z-z'|\leq s\varepsilon^{2/3}$) is motivated by the fact that the typical transversal fluctuation of a geodesic over a time interval of length $\varepsilon$ is of order $\varepsilon^{2/3}$ (see \cite[Theorem 1.1]{dsv22}). 

The first restriction ($M_{i}-f_{i}(z)-g_{i}(z)\leq s\varepsilon^{1/3}$) is motivated by the heuristic that inserting the temporal strip can compensate for a difference of at most order $\varepsilon^{1/3}$ between $f_{i}(z)+g_{i}(z)$ and its maximum. We make this intuition precise in the proof of \cref{l:localization}. \cite[Proposition 4.7]{HP24} establishes a similar estimate.
    
We refer to $X_{i}^{\mathrm{loc}}(s)$ as the ``localized'' version of $X_{i}$, since it depends only on the values of the landscape in a neighborhood of the near-maximizing points for $f_{i}(z)+g_{i}(z)$. We make a similar definition for $Y_{j}$,
    \begin{align*}
        Y_{j}^{\mathrm{loc}}(s) := \sup_{\substack{z,z'\in\mathbb{R} 
        \\ N_{j}-u_{j}(z)-v_{j}(z)\leq s\varepsilon^{1/3} 
        \\ |z-z'|\leq s\varepsilon^{2/3}}} \left(u_{j}(z)+\mathcal{L}(a,z;b,z')+v_{j}(z')\right)  - N_{j}. 
    \end{align*}

The rest of this subsection will be devoted to showing that, up to a bounded error, we can work with $X_{i}^{\mathrm{loc}}(s),Y_{j}^{\mathrm{loc}}(s)$ in place of $X_{i},Y_{j}$ in the proof of \cref{thm:variance}. 

In the next lemma, \cref{l:localization}, we show that the localized variables are equal to the original $X_{i}$ and $Y_{j}$ with high probability.
\begin{lemma}\label{l:localization}
Fix $\eta\in(0,1/2)$. There exist constants $C,c>0$, with possible dependence on $\eta,n,\vec x,\vec y$, such that, uniformly for $\eta\leq a<b\leq 1-\eta$, $s\in [1,\varepsilon^{-1/3}]$, and $i\in\llbracket n\rrbracket$,
\begin{align*}
    \mathbb{P}\left(X_{i}\neq X_{i}^{\mathrm{loc}}(s)\right)
    \leq Ce^{-cs}.
\end{align*}
\end{lemma}
In this lemma, the probability is taken with respect to the law of the landscape. 

To prove \cref{l:localization}, it suffices to show that the spatial locations at which the geodesic enters and exits the temporal strip satisfy both restrictions in the definition of $X_{i}^{\mathrm{loc}}(s)$ with high probability. 

For the second restriction, this will follow directly from \cite[Theorem 1.2]{dsv22}.  For the first restriction, we will need to bound the difference between $M_{i}$ and $f_{i}(Z_{i})+g_{i}(Z_{i})$, where $Z_{i}$ is the location of the geodesic at time $a$. The latter quantity differs from the contribution to the last passage value from outside the temporal strip ($f_{i}(Z_{i})+g_{i}(Z_{i}')$, where $Z_{i}'$ denotes the location of the geodesic at time $b$) by exactly $g_{i}(Z_{i}')-g_{i}(Z_{i})$. The next lemma studies this increment.
\begin{lemma}\label{l:profileincrement}
Fix $\eta\in(0,1/2)$ and $x_{i},y_{i}\in\mathbb{R}$, and define $Z_{i}':= \mathrm{argmax}_{z\in \mathbb{R}}\left(\mathcal{L}(0,x_{i};b,z)+g_{i}^{b}(z)\right)$.  Then there exist constants $C,c>0$, depending only on $\eta,x_{i},y_{i}$, such that, uniformly in $b\in[\eta,1-\eta]$, $h\in(0,1]$ and $s>0$,
\begin{align*}
    \mathbb{P}\left(\sup_{|z-Z_{i}'|\leq h}|g_{i}(z)-g_{i} (Z_{i}')|>s\sqrt{h}\right)\leq Ce^{-cs^{2}}.
\end{align*}
\end{lemma}
\begin{remark} In this lemma, we have implicitly assumed that the $z$ which maximizes $\mathcal{L}(0,x_{i};b,z)+g_{i} (z)$ is unique. For each fixed $b\in[\eta,1-\eta]$, this is true almost surely, and this follows from \cite[Lemma 9.5]{dov}.
\end{remark}
The proof of this lemma will appear in \cref{a:technical}. The argument proceeds by proving a similar result for Brownian motion and then applying the Brownian comparison result \cite[Corollary 1.3]{duncan2} to transfer it to the landscape. 
\begin{proof}[Proof of \cref{l:localization}]
We use $(Z_{i},Z_{i}')$ to denote the almost surely unique (see \cite[Theorem 12.1]{dov}) pair attaining the supremum in the definition of $X_{i}$. By the definition of $X_{i}^{\mathrm{loc}}(s)$, 
\begin{align}\label{e:firsteq}
    \mathbb{P}(X_{i}\neq X_{i}^{\mathrm{loc}}(s))
    \leq \mathbb{P}\left(|Z_{i}-Z_{i}'|>s\varepsilon^{2/3}\right) +\mathbb{P}\left(M_{i}-f_{i}(Z_{i})-g_{i}(Z_{i})>s\varepsilon^{1/3}\right).
\end{align}
We use $\pi$ to denote the almost surely unique (see \cite[Theorem 12.1]{dov}) geodesic between $(0,0)$ and $(1,0)$. Using the symmetries of the directed landscape \cite[Lemma 10.2]{dov}, we can write
\begin{align*}
    Z_{i}'-Z_{i}\overset{d}{=} \pi(b)-\pi(a)+\varepsilon(y_{i}-x_{i}).
\end{align*} Therefore, for $s\geq 2|y_{i}-x_{i}|,$
\begin{align*}
    \mathbb{P}\left(|Z_{i}'-Z_{i}|>s\varepsilon^{2/3}\right) \leq  \mathbb{P}\left(|\pi(b)-\pi(a)|>s\varepsilon^{2/3}-\varepsilon|y_{i}-x_{i}|\right) \leq \mathbb{P}\left(|\pi(b)-\pi(a)|>s\varepsilon^{2/3}/2\right),
\end{align*} where the second inequality follows from the observation that when $s\geq 2|y_{i}-x_{i}|, $ then $\varepsilon|y_{i}-x_{i}|\leq s\varepsilon^{2/3}/2$. We apply \cite[Theorem 1.2]{dsv22} and Markov's inequality to conclude that there exist $C,c>0$ such that the expression on the right-hand side is bounded by $C\exp{\left(-cs^{3}/8\right)}$. If necessary increasing $C$, we obtain the same bound on $\mathbb{P}(|Z_{i}'-Z_{i}|>s\varepsilon^{2/3})$ for $1\leq s<2|y_{i}-x_{i}|$.

Next, we focus on the second term of \eqref{e:firsteq}. We use $Z_{i}^*$ to denote the almost surely unique (see \cite[Lemma 9.5]{dov}) point which maximizes $f_{i}(z)+g_{i}(z)$. It follows from the definitions of $Z_{i},Z_{i}',$ and $Z_{i}^{*}$ that
\begin{align*}
    f_{i}(Z_{i})+\mathcal{L}(a,Z_{i};b,Z_{i}')+g_{i}(Z_{i}') \geq M_{i}+\mathcal{L}(a,Z_{i}^*;b,Z_{i}^*).
\end{align*}
Therefore, 
\begin{align}\label{e:terms}
    M_{i}-f_{i}(Z_{i})-g_{i}(Z_{i}) \leq \mathcal{L}(a,Z_{i};b,Z_{i}')-\mathcal{L}(a,Z_{i}^*;b,Z_{i}^*)+g_{i}(Z_{i}')-g_{i}(Z_{i}).
\end{align}
We will reduce to studying each term, one by one. As before, we apply the symmetries of the landscape \cite[Lemma 10.2]{dov} to see that 
\begin{align*}
    \mathcal{L}(a,Z_{i};b,Z_{i}') \overset{d}{=}\mathcal{L}(a,\pi(a);b,\pi(b)) -2(y_{i}-x_{i})(\pi(b)-\pi(a))-(y_{i}-x_{i})^{2}\varepsilon.
\end{align*}
Thus, 
\begin{align}\label{e:ref1}
    \mathbb{P}\left(\mathcal{L}(a,Z_{i};b,Z_{i}')>\frac{s}{3}\varepsilon^{1/3}\right) 
    & \leq \mathbb{P}\left(\mathcal{L}(a,\pi(a);b,\pi(b))>\frac{s}{6}\varepsilon^{1/3}\right) +\mathbb{P}\left(2(x_{i}-y_{i})(\pi(b)-\pi(a))>\frac{s}{6}\varepsilon^{1/3}\right).
\end{align} Applying \cite[Theorem 1.2]{dsv22}, we can bound the right-hand side by $Ce^{-cs^{3/2}}+Ce^{-cs^{3}}\leq C'e^{-c's^{3/2}}.$

Next, we note that since $Z_{i}^*$ is measurable with respect to the data outside the temporal strip $(a,b)\times \mathbb{R}$, it is independent of the landscape on the temporal strip $(a,b)\times\mathbb{R}$. Therefore, by the scaling and stationarity properties of the landscape, $\mathcal{L}(a,Z_{i}^*;b,Z_{i}^*)\overset{d}{=}\varepsilon^{1/3}\mathcal{L}(0,0;1,0).$ Consequently, applying \cite[Theorem 2.11]{dsv22}, we obtain
\begin{align}\label{e:ref2}
    \mathbb{P}\left(|\mathcal{L}(a,Z_{i}^*;b,Z_{i}^*)|>s\varepsilon^{1/3}/3\right)\leq Ce^{-cs^{3/2}}.
\end{align}
To bound the final terms in \eqref{e:terms}, we see that
\begin{align*}
    \mathbb{P}\left(|g_{i}(Z_{i}')-g_{i}(Z_{i})|>s\varepsilon^{1/3}/3\right) \leq \mathbb{P}\left(|Z_{i}-Z_{i}'|>s\varepsilon^{2/3}\right)
    +\mathbb{P}\left( \sup_{|z-Z_{i}'|\leq s\varepsilon^{2/3}}|g_{i}(z)-g_{i}(Z_{i}')|>s\varepsilon^{1/3}/3\right).
\end{align*} 
The first term is already bounded by $Ce^{-cs^{3}}$ by the bound on the first term in \eqref{e:firsteq}.  To bound the second term, we note that $Z_{i}'$ is the maximizer of $\mathcal{L}(0,x_{i};b,z)+g_{i}(z)$. We apply \cref{l:profileincrement} with $h$ in that notation taken to be $s\varepsilon^{2/3}$ and $s$ in that notation taken to be $\sqrt{s}/3$. As a result, we obtain
\begin{align}\label{e:ref3}
    \mathbb{P}\left(\sup_{|z-Z_{i}'|\leq s\varepsilon^{2/3}}|g_{i}(z)-g_{i}(Z_{i}')|>s\varepsilon^{1/3}/3\right) \leq Ce^{-cs}.
\end{align}
Combining the estimates, we can bound \eqref{e:firsteq} by $C(e^{-cs^{3}}+e^{-cs^{3/2}}+e^{-cs}) \leq C'e^{-c's}.$
\end{proof}
In addition to showing that $X_{i}$ and $X_{i}^{\mathrm{loc}}(s)$ agree with high probability, it is also important for us to control the magnitude of their difference when they disagree. Towards this goal, we obtain bounds on the moments of the localized and unlocalized variables. This is the content of the next lemma.

\begin{lemma}\label{l:moments}
Fix $\eta\in(0,1/2)$ and $p\geq 1$. There exists a constant $C:=C(\eta,p,n,\vec x,\vec y)<\infty$ such that, uniformly over $\eta\leq a<b\leq 1-\eta$, $s\geq 1$, and $i\in\llbracket n\rrbracket$,
\begin{align*}
    \mathbb{E}\left[|X_{i}|^{p}\right]\leq C\varepsilon^{p/3}, & &  \mathbb{E}\left[|X_{i}^{\mathrm{loc}}(s)|^{p}\right] \leq C\varepsilon^{p/3}.
\end{align*}
\end{lemma}
\begin{remark}\label{r:Mmoments}
By independence of temporal increments, time-shift invariance, and metric composition, $M_i\overset{d}{=}\mathcal{L}(0,x_i;1-\varepsilon,y_i).$ Since $1-\varepsilon\geq 2\eta$, it follows from \cite[Proposition 10.6]{dov} that, for every $p\geq1$, $\mathbb{E}[|M_i|^p]\leq C,$ uniformly over $\eta\leq a<b\leq1-\eta$ and $i\in\llbracket n\rrbracket$. The same bound holds for the $N_i$.
\end{remark}
The proof of \cref{l:moments} proceeds by first establishing the moment bounds for the original unlocalized variables. We then use the bounds $\mathcal{L}(a,Z_{i}^*;b,Z_{i}^*)\leq X_{i}^{\mathrm{loc}}(s)\leq X_{i}$ to study the localized variables.
\begin{proof}
As in the proof of \cref{l:localization}, we use $(Z_{i},Z_{i}')$ to denote the almost surely unique pair attaining the supremum in the definition of $X_{i}$ and we use $Z_{i}^*$ to denote the almost surely unique point which maximizes $f_{i}(z)+g_{i}(z)$. Since $(Z_{i},Z_{i}')$ attains the supremum and the pair $(Z_{i}^*,Z_{i}^*)$ is an admissible point in the definition of $X_{i}^{\mathrm{loc}}(s)$, we conclude
\begin{align*}
    \mathcal{L}(a,Z_{i}^*;b,Z_{i}^*) &\leq X_{i}^{\mathrm{loc}}(s) \leq X_{i} \leq \mathcal{L}(a,Z_{i};b,Z_{i}') +g_{i}(Z_{i}')-g_{i}(Z_{i}),
\end{align*}
where the third inequality follows from the observation that  $f_{i}(Z_{i})+g_{i}(Z_{i})\leq M_{i}$.  Applying \eqref{e:ref1}, \eqref{e:ref2}, \eqref{e:ref3} and the bound on the first term in \eqref{e:firsteq}, we obtain, for $1\leq r\leq\varepsilon^{-1/3}$,
\begin{align}\label{e:preceding}
    \mathbb{P}\left(|X_{i}|>r\varepsilon^{1/3}\right) & \leq C\left(e^{-cr^{3/2}}+e^{-cr^{3}}+e^{-cr}\right) \leq C'e^{-c'r}.
\end{align}
We estimate the contributions to the moments from $ |X_{i}|\leq 1 $ and $ |X_{i}|>1 $ separately. We can perform tail integration to see that
\begin{align}\label{e:prec1}
    \mathbb{E}\left[|X_{i}|^{p}\mathbf{1}_{\{|X_{i}|\leq 1\}}\right] &\leq p\int_0^1 t^{p-1}\mathbb{P}(|X_{i}|>t)dt\leq \varepsilon^{p/3}+Cp\varepsilon^{p/3}\int_{1}^{\varepsilon^{-1/3}}r^{p-1}e^{-cr}\,dr \leq C\varepsilon^{p/3}.
\end{align}
Furthermore, by \cref{r:Mmoments}, $\mathbb{E}[|M_i|^{2p}]\leq C$. Therefore, since $X_{i}=\mathcal{L}(0,x_{i};1,y_{i})-M_{i}$, it follows that $\mathbb{E}[|X_{i}|^{2p}]\leq C$. Applying Cauchy-Schwarz and \eqref{e:preceding}, we obtain
\begin{align}\label{e:prec2}
    \mathbb{E}\left[|X_{i}|^{p}\mathbf{1}_{\{|X_{i}|>1\}}\right] &\leq \mathbb{E}[|X_{i}|^{2p}]^{1/2} \mathbb{P}(|X_{i}|>1)^{1/2} \leq Ce^{-c\varepsilon^{-1/3}}\leq C\varepsilon^{p/3}.
\end{align}
Combining \eqref{e:prec1} and \eqref{e:prec2} implies $\mathbb{E}[|X_{i}|^{p}]\leq C\varepsilon^{p/3}$.

To show the second result from the lemma, we note that for all $s\geq 1$, $\mathcal{L}(a,Z_{i}^*;b,Z_{i}^*)\leq X_{i}^{\mathrm{loc}}(s)\leq X_{i}.$ Since $\mathcal{L}(a,Z_{i}^*;b,Z_{i}^*)$ has the law of $\varepsilon^{1/3}\mathcal{L}(0,0;1,0)$ after applying rescaling and translation symmetries of the landscape, this implies
\begin{align*}
    \mathbb{E}\left[|X_{i}^{\mathrm{loc}}(s)|^{p}\right] &\leq \mathbb{E}\left[|\mathcal{L}(a,Z_{i}^*;b,Z_{i}^*)|^{p}\right] +\mathbb{E}[|X_{i}|^{p}] \leq C\varepsilon^{p/3}.
\end{align*}
\end{proof}
We will also show that, up to a controllable error, we can work with $\mathrm{Cov}_{a,b}(X_{i}^{\mathrm{loc}},Y_{j}^{\mathrm{loc}})$ instead of $\mathrm{Cov}_{a,b}(X_{i},Y_{j})$. For the rest of the section, we define $m:=\varepsilon^{-1/3}$ and use the shorthand $X_{i}^{\mathrm{loc}}:=X_{i}^{\mathrm{loc}}(m),$ and $Y_{j}^{\mathrm{loc}}:=Y_{j}^{\mathrm{loc}}(m).$ With this choice of $m$, \cref{l:localization} ensures that the probability that the localized and original variables differ decays faster than any power of $\varepsilon$.
\begin{lemma}\label{l:dif} Fix $\eta\in(0,1/2)$. For every $K>0$, there exists a constant $C:=C(K,\eta,n,\vec x,\vec y)<\infty$ such that, uniformly over $\eta\leq a<b\leq 1-\eta$ and $i,j\in\llbracket n\rrbracket$,
\begin{align*}
\int_{(C(\mathbb{R})^{n})^{4}}\left(\prod_{\ell\ne i}|M_\ell|\right)\left(\prod_{k\ne j}|N_{k}|\right)\left|\mathrm{Cov}_{a,b}(X_{i},Y_{j})-\mathrm{Cov}_{a,b}(X_{i}^{\mathrm{loc}},Y_{j}^{\mathrm{loc}}) \right| \nu_a^{\otimes2}(d\vec f,d\vec u)\mu_b^{\otimes2}(d\vec g,d\vec v) \leq C\varepsilon^{K}.
\end{align*} 
\end{lemma} 
\begin{proof} First, we note that we can rewrite the covariances as
\begin{align} 
    \mathrm{Cov}_{a,b}(X_{i},Y_{j})-\mathrm{Cov}_{a,b}(X_{i}^{\mathrm{loc}},Y_{j}^{\mathrm{loc}}) = \mathrm{Cov}_{a,b}(X_{i}-X_{i}^{\mathrm{loc}},Y_{j}) +\mathrm{Cov}_{a,b}(X_{i}^{\mathrm{loc}},Y_{j}-Y_{j}^{\mathrm{loc}}).\label{e:covdif}
\end{align} 
We will focus on the first term on the right-hand side, since the second term can be addressed in an identical fashion. Applying Cauchy--Schwarz, H\"older, and Jensen, we obtain
\begin{multline}
    \int_{(C(\mathbb{R})^{n})^{4}} \left(\prod_{\ell\ne i}|M_\ell|\right) \left(\prod_{k\ne j}|N_{k}|\right)\left|\mathrm{Cov}_{a,b}(X_{i}-X_{i}^{\mathrm{loc}},Y_{j})\right| \nu_a^{\otimes2}(d\vec f,d\vec u) \mu_b^{\otimes2}(d\vec g,d\vec v)
    \\ \leq \int_{(C(\mathbb{R})^{n})^{4}} \left(\prod_{\ell\ne i}|M_\ell|\right) \left(\prod_{k\ne j}|N_{k}|\right)\mathbb{E}_{a,b}\left[|X_{i}-X_{i}^{\mathrm{loc}}|^{2}\right]^{1/2}\mathbb{E}_{a,b}\left[|Y_{j}|^{2}\right]^{1/2} \nu_a^{\otimes2}(d\vec f,d\vec u) \mu_b^{\otimes2}(d\vec g,d\vec v)
    \\ \leq \mathbb{E}\left[ \prod_{\ell\neq i}|M_{\ell}|^{2}\cdot \prod_{k\neq j}|N_{k}|^{2}\right]^{1/2} \mathbb{E}\left[|X_{i}-X_{i}^{\mathrm{loc}}|^{4}\right]^{1/4}  \mathbb{E}\left[|Y_{j}|^{4}\right]^{1/4}.\label{e:bigbig} 
\end{multline}
We can apply \cref{r:Mmoments} and H\"older's inequality to the $M_{\ell},N_{\ell}$ to conclude that the first factor is bounded uniformly over $a,b$ satisfying $\eta\leq a<b\leq 1-\eta$ by a constant which may depend on $\eta,n,\vec x,\vec y$.

By \cref{l:moments}, the third factor in \eqref{e:bigbig} is bounded by $C\varepsilon^{1/3}$. To bound the second factor, we first observe that, uniformly over $1\leq s\leq\varepsilon^{-1/3}$, then Cauchy-Schwarz, \cref{l:moments}, and \cref{l:localization} together imply
\begin{align}
    \mathbb{E}\left[|X_{i}-X_{i}^{\mathrm{loc}}(s)|^{4}\right]^{1/4} &\leq \mathbb{E}\left[|X_{i}-X_{i}^{\mathrm{loc}}(s)|^8\right]^{1/8}\mathbb{P}(X_{i}\neq X_{i}^{\mathrm{loc}}(s))^{1/8} \leq C\varepsilon^{1/3}e^{-cs}.
    \label{e:localizationfourth}
\end{align}
Taking $s=m=\varepsilon^{-1/3}$, we see that for every $K>0$, there exists $C_{K}>0$ such that 
\begin{align*}
    \mathbb{E}\left[|X_{i}-X_{i}^{\mathrm{loc}}|^{4}\right]^{1/4} &\leq C\varepsilon^{1/3}e^{-c\varepsilon^{-1/3}} \leq C_{K}\varepsilon^K.
\end{align*}
Substituting these estimates into \eqref{e:bigbig} and performing the same calculation for the second covariance term in \eqref{e:covdif} finishes the proof.
\end{proof}
\subsection{Covariance Bound for the Localized Variables}\label{ss:covloc}
In this subsection, we bound the integral which appears in \cref{l:cov1}, below, which contains the covariance of the localized variables  $\mathrm{Cov}_{a,b}(X_{i}^{\mathrm{loc}},Y_{j}^{\mathrm{loc}})$ in the integrand. It is fairly direct to obtain an upper bound of order $\varepsilon^{2/3}$ on this quantity by a calculation similar to that in \eqref{e:bigbig}.  In \cref{l:cov1}, we obtain a bound of order $\varepsilon^{4/3}$. To do so, we will need to use the spatial mixing property of the directed landscape. In \cref{l:spatialmixing}, we prove a version of this property, based on the property established in \cite[Theorem 3.4]{HP24}, which is adapted to our applications in this article. 

The main result of this subsection is the next lemma. 
\begin{lemma}\label{l:cov1} Fix $\eta\in(0,1/2)$. There exists a constant $C:=C(\eta,n,\vec x,\vec y)<\infty$ such that, uniformly over $\eta\leq a<b\leq 1-\eta$ and $i,j\in\llbracket n\rrbracket$,
\begin{align*}
\int_{(C(\mathbb{R})^{n})^{4}} \left(\prod_{\ell\ne i}|M_\ell|\right) \left(\prod_{k\ne j}|N_{k}|\right) \left| \mathrm{Cov}_{a,b}(X_{i}^{\mathrm{loc}},Y_{j}^{\mathrm{loc}}) \right| \nu_a^{\otimes2}(d\vec f,d\vec u) \mu_b^{\otimes2}(d\vec g,d\vec v) \leq C\varepsilon^{4/3}.
\end{align*}
\end{lemma}
In the proof of this result, we recall the dependence of the localized variables on a parameter $s$, see \cref{ss:locdef}. The choice of $s$ in $X_{i}^{\mathrm{loc}}(s)$ and $Y_{j}^{\mathrm{loc}}(s)$ creates a tradeoff. Increasing $s$ enlarges the sets of admissible pairs. By \cref{l:localization}, the probability that the localization doesn't involve the true supremum decays exponentially in $s$. However, increasing $s$ also enlarges the spatial regions in the localized definitions,  which may decrease the distance between them, and which thus may weaken the covariance bound derived from mixing estimates. For instance, choosing  $s=\varepsilon^{-1/3}$ as in \cref{l:dif} ensures that the error of \cref{l:localization} is negligible, but  the spatial regions in the definitions of $X_{i}^{\mathrm{loc}}$ and $Y_{j}^{\mathrm{loc}}$ may still overlap.

In the proof, we will choose $s$ based on the realization of the complement of the temporal strip. We will find the smallest value of $s$ such that the sets of $s\varepsilon^{1/3}$-near-maximizers of $f_{i}(z)+g_{i}(z)$ and $u_{j}(z)+v_{j}(z)$ come within  $5s\varepsilon^{2/3}$ of one another. 

We introduce some helpful notation. For $s>0$, we define the near-maximizer sets
\begin{align*}
    A_{i}(s):=\{z| M_{i}-f_{i}(z)-g_{i}(z)\leq s\varepsilon^{1/3}\}, & & B_{j}(s):=\{z|N_{j}-u_{j}(z)-v_{j}(z)\leq s\varepsilon^{1/3}\}.
\end{align*} 
These are the collection of  possible locations at $t=a$ in the definitions of $X_{i}^{\mathrm{loc}}(s)$ and $Y_{j}^{\mathrm{loc}}(s)$. To account for the possible locations at $t=b$, we define corresponding enlarged sets
\begin{align*}
    A_{i}'(s):=\{z| \exists w \in A_{i}(s) \text{ such that } |z-w|\leq s\varepsilon^{2/3}\}, & & B_{j}'(s):=\{z| \exists w\in B_{j}(s) \text{ such that } |z-w|\leq s\varepsilon^{2/3}\}.
\end{align*} 
For every admissible pair $(z,z')$ in the definition of $X_{i}^{\mathrm{loc}}(s)$, the $z$ and $z'$ belong to a common connected component of $A_{i}'(s)$, and likewise for $Y_{j}^{\mathrm{loc}}(s)$ and $B_{j}'(s)$. 

To this end, we define the notation
\begin{align*}
    R_{ij}:=\inf_{z,z'\in\mathbb{R}}\max\{\varepsilon^{-1/3}(M_{i}-f_{i}(z)-g_{i}(z)),\varepsilon^{-1/3}(N_{j}-u_{j}(z')-v_{j}(z')),(5\varepsilon^{2/3})^{-1}|z-z'| \}.
\end{align*} 
When $R_{ij}<r$, there exist points in $A_{i}(r)$ and $B_{j}(r)$ within distance $5r\varepsilon^{2/3}$ of one another. In contrast, when $R_{ij}\geq r$, for every $0<s\leq r/2$ and $i,j$, the distance between $A'_{i}(s)$ and $B_{j}'(s)$ is bounded below by $4r\varepsilon^{2/3}$.

The spatial mixing estimate of \cite[Theorem 3.4]{HP24} depends both on the distance between the two collections of intervals and on the number of intervals in each collection. For $s>0$, we use $K_{s}(f_{i},g_{i})$ and $K_{s}(u_{j},v_{j})$ to denote the minimum number of intervals of length $s^{2}\varepsilon^{2/3}$ required to cover $A_{i}(s)$ and $B_{j}(s)$, respectively.

With this setup in hand, we study the case that $R_{ij}<r$.
\begin{lemma}\label{l:conditionalcollision}
Fix $\eta\in(0,1/2)$. There exists $C=C(\eta)<\infty$ such that, uniformly over $\eta\leq a<b\leq 1-\eta$, $r\geq 5$, and $i,j\in\llbracket n\rrbracket$,
\begin{align*}
    \mathbb{P}(R_{ij}<r\big| f_{i},g_{i})\leq C r^{2}\varepsilon^{2/3}K_{r}(f_{i},g_{i}).
\end{align*}
\end{lemma} 
To prove this, we cover $A_{i}(r)$ by intervals of length $r^{2}\varepsilon^{2/3}$ and then enlarge each interval by $5r\varepsilon^{2/3}$ on either side. If $R_{ij}<r$, then at least one of the new enlarged intervals must contain an $r\varepsilon^{1/3}$-near-maximizer of $u_{j}(z)+v_{j}(z)$. What remains then is to estimate the probability that $u_{j}(z)+v_{j}(z)$ comes within $r\varepsilon^{1/3}$ of its global maximum somewhere in a prescribed interval of length of order $r^{2}\varepsilon^{2/3}$. We will use the Brownian comparison of \cite[Corollary 1.3]{duncan2} to show that this probability is at most $Cr^{2}\varepsilon^{2/3}$. Finally, we take a union bound over the $K_{r}(f_{i},g_{i})$ relevant intervals.
\begin{proof}
We fix $f_{i},g_{i}$, and let $\{I_\alpha\}_{\alpha\in\llbracket K_{r}(f_{i},g_{i})\rrbracket}$ be a collection of intervals of length $r^{2}\varepsilon^{2/3}$ which cover $A_{i}(r)$. On the event $\{R_{ij}<r\}$, there exist $z\in A_{i}(r)$ and $z'\in B_{j}(r)$ such that all three terms in the definition of $R_{ij}$ are strictly less than $r$. 

We define a new collection of sets $\{I_\alpha'\}_{\alpha\in\llbracket K_{r}(f_{i},g_{i})\rrbracket}$, where each $I_{\alpha}'$ is defined by enlarging $I_\alpha$ on both sides by $5r\varepsilon^{2/3}$, so that $|I_\alpha'|=(r^{2}+10r)\varepsilon^{2/3} \leq 3r^{2}\varepsilon^{2/3},$ where the inequality follows from $r\geq 5$.

Without loss of generality, we assume that $(r^{2}+10r)\varepsilon^{2/3}\leq 1$. If not, $1\leq (r^{2}+10r)\varepsilon^{2/3}K_{r}(f_{i},g_{i})$, and the bound in the lemma statement follows immediately. For any $\alpha\in\llbracket K_{r}(f_{i},g_{i})\rrbracket$, there exists $k\in\mathbb{Z}$ such that $I_\alpha'\subseteq[k+1,k+4]$. For $k$ chosen to satisfy this containment, it follows that
\begin{multline*}
    \mathbb{P}\left(N_{j}-\sup_{z\in I_\alpha'}(u_{j}(z)+v_{j}(z))<r\varepsilon^{1/3}\bigg|f_{i},g_{i}\right)\\\leq\mathbb{P}\left(\sup_{z\in[k,k+5]}(u_{j}(z)+v_{j}(z))-\sup_{z\in I_\alpha'}(u_{j}(z)+v_{j}(z))<r\varepsilon^{1/3}\bigg|f_{i},g_{i}\right).
\end{multline*}
By scaling and spatial stationarity of the parabolically adjusted Airy$_{2}$ process, we have
\begin{multline*}
    (u_{j}+v_{j})(k+z)-(u_{j}+v_{j})(k)\\ \overset{d}{=} a^{1/3}\left(\mathcal{P}_{1}(a^{-2/3}z)-\mathcal{P}_{1}(0)\right) +(1-b)^{1/3}\left( \widetilde{\mathcal{P}}_{1}((1-b)^{-2/3}z) -\widetilde{\mathcal{P}}_{1}(0)\right) +\mu_{k} z,
\end{multline*}
for a pair of independent parabolic Airy processes and with $\mu_{k}=-2\left((k-x_{j})/a+(k-y_{j})/(1-b)\right)$. For $a,1-b\geq\eta$, we can apply \cite[Corollary 1.3]{duncan2} with $T=5\eta^{-2/3}$. We use the notation $W_{k}(z):=2W(z)+\mu_{k}z$, where $W(z)$ is a standard Brownian motion. Then \cite[Corollary 1.3]{duncan2} yields
\begin{multline*}
    \mathbb{P}\left(N_{j}-\sup_{z\in I_\alpha'}(u_{j}(z)+v_{j}(z))<r\varepsilon^{1/3}\bigg|f_{i},g_{i}\right) \leq C_\eta\mathbb{P}\left(\sup_{z\in[0,5]}W_{k}(z)-\sup_{z\in I_\alpha'-k}W_{k}(z)<r\varepsilon^{1/3}\right)
    \\ \overset{*}{\leq} C_\eta\left(r^{2}\varepsilon^{2/3}+|I_\alpha'|\right)e^{-c\mu_{k}^{2}}\leq C_\eta (r^{2}+10r)\varepsilon^{2/3},
\end{multline*}
where $(*)$ follows from \eqref{e:onebound}. Furthermore, this bound is uniform in $\alpha$. On the event $\{R_{ij}<r\}$, there exists $\alpha\in\llbracket K_{r}(f_{i},g_{i})\rrbracket$ such that $N_{j}-\sup_{z\in I_\alpha'}(u_{j}(z)+v_{j}(z))<r\varepsilon^{1/3}.$ Thus, taking a union bound over $\alpha$, and enlarging the constant slightly, we obtain $\mathbb{P}(R_{ij}<r\big| f_{i},g_{i}) \leq C_\eta r^{2}\varepsilon^{2/3}K_{r}(f_{i},g_{i}).$
\end{proof}
Next, we would like to study the event $\{R_{ij}\geq r\}$. We will establish a bound on the conditional covariance of $X_i^{\mathrm{loc}}(s)$ and $Y_j^{\mathrm{loc}}(s)$ on this event. In this case, when $1\leq s\leq r/2$, $A_i'(s)$ and $B_j'(s)$ are separated by at least $4r\varepsilon^{2/3}$. The next lemma is an application of the spatial mixing estimate of \cite[Theorem 3.4]{HP24} in this setting.
\begin{lemma}\label{l:spatialmixing}
There exist constants $C,c>0$ such that, uniformly over $\eta\leq a<b\leq 1-\eta$, $r\geq 5$, $1\leq s\leq r/2$, and $i,j\in\llbracket n\rrbracket$,
on the event $\{R_{ij}\geq r\}$, we have
\begin{align*}
    \left|\mathrm{Cov}_{a,b} (X_{i}^{\mathrm{loc}}(s),Y_{j}^{\mathrm{loc}}(s))\right|\leq Ce^{-cr^{3}}K_{s}(f_{i},g_{i})K_{s}(u_{j},v_{j}) \mathbb{E}_{a,b}\left[ |X_{i}^{\mathrm{loc}}(s)|^{4}\right]^{1/4}\mathbb{E}_{a,b}\left[|Y_{j}^{\mathrm{loc}}(s)|^{4}\right]^{1/4}.
\end{align*}
\end{lemma}

\begin{proof}
Since $f_{i}(z)+g_{i}(z)$ and $u_{j}(z)+v_{j}(z)$ are continuous functions and they each tend to $-\infty$ as $|z|\to\infty$ by \cite[Corollary 10.7]{dov}, the sets $A_{i}(s)$ and $B_{j}(s)$ are compact. Consequently, their enlargements $A_{i}'(s)$ and $B_{j}'(s)$ are also compact and consist of finite unions of compact intervals. On the event $\{R_{ij}\geq r\}$, since $s\leq r/2$,  $\mathrm{dist}(A_{i}(s),B_{j}(s))\geq 5r\varepsilon^{2/3}.$ This implies $\mathrm{dist}(A_{i}'(s),B_{j}'(s))\geq 4r\varepsilon^{2/3}.$

Next, we will prove a bound on the number of connected components of $A_{i}'(s)$ in terms of $K_s(f_i,g_i)$. Although enlarging $A_{i}(s)$ does not increase the number of connected components, a single interval contributing to $K_{s}(f_{i},g_{i})$ may contain several connected components of $A_i(s)$. We will use the notation $\kappa_{ij}(s)$ to denote the maximum of the number of connected components of $A_{i}'(s)$ and $B_{j}'(s)$. Each connected component of $A_{i}'(s)$ contains a point of $A_{i}(s)$, and any two such points belonging to distinct connected components are separated by at least $2s\varepsilon^{2/3}$.  Consequently, for any interval of length $s^{2}\varepsilon^{2/3}$, the points of $A_{i}(s)$ lying in that interval belong to at most $1+s/2$ distinct connected components of $A_{i}'(s)$. Applying the same argument to $B_{j}'(s)$, we obtain
\begin{align*}
    \kappa_{ij}(s) &\leq (1+s/2)\max\{K_{s}(f_{i},g_{i}),K_{s}(u_{j},v_{j})\} \leq CrK_{s}(f_{i},g_{i})K_{s}(u_{j},v_{j}).
\end{align*}
The second inequality follows from $s\leq r/2$.

Any pair $(z,z')$ in the definition of $X_{i}^{\mathrm{loc}}(s)$ must belong to a shared connected component of $A_{i}'(s)$, and the same holds for $Y_{j}^{\mathrm{loc}}(s)$ and $B_{j}'(s)$.

Without loss of generality, we can equalize the cardinalities of the two collections of intervals of connected components of $A_i'(s)$ and $B_j'(s)$ (making both equal to $\kappa_{ij}(s)$) by adding disjoint compact intervals to the smaller collection at distance at least $4r\varepsilon^{2/3}$ from both collections, so that the lower bound on the distance between the two collections is preserved.

Finally, we can apply \cite[Theorem 3.4]{HP24} with $T=\varepsilon$ and $D\geq 4r\varepsilon^{2/3}$ to obtain
\begin{align*}
    \left|\mathrm{Cov}_{a,b}(X_{i}^{\mathrm{loc}}(s),Y_{j}^{\mathrm{loc}}(s))\right|\leq C\kappa_{ij}(s)e^{-cr^{3}} \mathbb{E}_{a,b}\left[|X_{i}^{\mathrm{loc}}(s)|^{4}\right]^{1/4}\mathbb{E}_{a,b}\left[|Y_{j}^{\mathrm{loc}}(s)|^{4}\right]^{1/4}.
\end{align*}
To finish the proof, we substitute in the bound on $\kappa_{ij}(s)$ and absorb the factor of $r$ into the exponential.
\end{proof}
Next, we will combine \cref{l:conditionalcollision} and \cref{l:spatialmixing} to prove \cref{l:cov1}. The proof begins with the contribution from the case that $R_{ij}<5$. In this case, we can simply apply \cref{l:conditionalcollision} and the moment bounds of \cref{ss:locdef}. We decompose the case $R_{ij}\geq 5$ into events of the form $r\leq R_{ij}<2r$, where $r=5\cdot2^k$ for $k\in\mathbb{Z}_{\geq 0}$. The upper bound allows us to apply \cref{l:conditionalcollision} and the lower bound allows us to apply \cref{l:spatialmixing} with $s=\min\{m,r/2\}$. 
\begin{proof}[Proof of \cref{l:cov1}]
We first consider the contribution in the case that $R_{ij}<5$. By Cauchy--Schwarz and the arithmetic-geometric mean inequality, we obtain
\begin{align*}
    \left(\prod_{\ell\neq i}|M_\ell|\right)\left(\prod_{k\neq j}|N_{k}|\right)\left|\mathrm{Cov}_{a,b}(X_{i}^{\mathrm{loc}},Y_{j}^{\mathrm{loc}})\right| 
    \leq \frac{1}{2}\left(\prod_{\ell\neq i}|M_\ell|^{2}\right)\mathrm{Var}_{a,b}(X_{i}^{\mathrm{loc}})+\frac{1}{2}\left(\prod_{k\neq j}|N_{k}|^{2}\right)\mathrm{Var}_{a,b}(Y_{j}^{\mathrm{loc}}).
\end{align*} 
We will begin by restricting to the event $\{R_{ij}<5\}$, after which we can reduce to showing a bound on
\begin{align}\label{e:smalleq2}
   \int_{C(\mathbb{R})^{2n}} \left(\prod_{\ell\neq i}|M_\ell|^{2}\right)\mathrm{Var}_{a,b}(X_{i}^{\mathrm{loc}})\mathbb{P}(R_{ij}<5\big| \vec f,\vec g)\nu_a(d\vec f)\mu_b(d\vec g),
\end{align}
as well as the analogous expression with the roles of $(f_{i},g_{i})$ and $(u_{j},v_{j})$ interchanged. Although for this part of the argument, we  only require the $r=5$ case, we will also consider all $r\geq5$, since we will use this later in the proof. Since $R_{ij}$ depends only on $f_{i},g_{i},u_{j},v_{j}$ and $(u_{j},v_{j})$ is independent of $(\vec f,\vec g)$ it follows that, for every $r\geq 5$,
\begin{align*}
    \mathbb{P}(R_{ij}<r\big|\vec f,\vec g)
    =\mathbb{P}(R_{ij}<r\big| f_{i},g_{i}).
\end{align*} In the notation of \cite[Lemma 6.4]{HP24}, we can write
$K_{r}(f_{i},g_{i})=N_{r\varepsilon^{1/3}}(f_{i}+g_{i})$. Therefore, applying  \cref{l:conditionalcollision} and then \cite[Lemma 6.4]{HP24}, uniformly over $5\leq r\leq\varepsilon^{-1/3}$, we obtain
\begin{align}
    \mathbb{E}\left[\mathbb{P}(R_{ij}<r\big|\vec f,\vec g)^{4}\right]^{1/4} \leq Cr^{2}\varepsilon^{2/3} \mathbb{E}[K_{r}(f_{i},g_{i})^{4}]^{1/4} \leq Cr^{2}\varepsilon^{2/3}.
    \label{e:collisionfourth}
\end{align}
When $r\varepsilon^{1/3}>1$, the final bound of \eqref{e:collisionfourth} follows immediately, since the left-hand side is bounded by $1$. Next, applying Jensen's inequality and \cref{l:moments}, we conclude that,  uniformly over $s\geq 1$,
\begin{align}
    \mathbb{E}\left[ \mathrm{Var}_{a,b}(X_{i}^{\mathrm{loc}}(s))^{2} \right]^{1/2} &\leq \mathbb{E}\left[|X_{i}^{\mathrm{loc}}(s)|^{4}\right]^{1/2}\leq C\varepsilon^{2/3}. \label{e:variancefourth}
\end{align}
Consequently, applying H\"older's inequality, \eqref{e:smalleq2} is bounded by
\begin{align*}
    \mathbb{E}\left[\prod_{\ell\neq i}|M_\ell|^8\right]^{1/4} \mathbb{E}\left[ \mathrm{Var}_{a,b}(X_{i}^{\mathrm{loc}})^{2} \right]^{1/2} \mathbb{E}\left[ \mathbb{P}(R_{ij}<5\big|\vec f,\vec g)^{4} \right]^{1/4} \leq C\varepsilon^{4/3}.
\end{align*}
In the equation above, we used the uniform moment bounds on the $M_\ell$ from \cref{r:Mmoments}. The analogous estimate also holds when the roles of the two collections of exterior profiles are exchanged.

We turn to studying the event $\{R_{ij}\geq 5\}$, writing $\{R_{ij}\geq 5\} =\bigsqcup_{k=0}^{\infty}\{5\cdot 2^k\leq R_{ij}<5\cdot 2^{k+1}\}.$ We consider a fixed $k\geq 0$ and define $m_{k}:=\min\{m,5\cdot 2^{k-1}\}$. By bilinearity of covariance and the triangle inequality, we have
\begin{align}\label{e:covdecomp}
    \begin{split} \left|\mathrm{Cov}_{a,b}(X_{i}^{\mathrm{loc}},Y_{j}^{\mathrm{loc}})\right|  & \leq\left|\mathrm{Cov}_{a,b}(X_{i}^{\mathrm{loc}}-X_{i}^{\mathrm{loc}}(m_{k}),Y_{j}^{\mathrm{loc}})\right| \\ & +\left|\mathrm{Cov}_{a,b}(X_{i}^{\mathrm{loc}}(m_{k}),Y_{j}^{\mathrm{loc}}-Y_{j}^{\mathrm{loc}}(m_{k}))\right| +\left|\mathrm{Cov}_{a,b}(X_{i}^{\mathrm{loc}}(m_{k}), Y_{j}^{\mathrm{loc}}(m_{k}))\right|.
    \end{split}
\end{align}
We will address each term separately, starting with the third term. We note that $1\leq m_{k}\leq 5\cdot 2^{k-1}$, and we can therefore apply \cref{l:spatialmixing} on $\{R_{ij}\geq 5\cdot 2^k\}$ with $r=5\cdot 2^k$ and $s=m_{k}$ to obtain
\begin{align*}
 \left|\mathrm{Cov}_{a,b}(X_{i}^{\mathrm{loc}}(m_{k}),Y_{j}^{\mathrm{loc}}(m_{k}))\right| & \leq Ce^{-c2^{3k}} K_{m_{k}}(f_{i},g_{i})K_{m_{k}}(u_{j},v_{j})\mathbb{E}_{a,b}\left[|X_{i}^{\mathrm{loc}}(m_{k})|^{4}\right]^{1/4}\mathbb{E}_{a,b}\left[|Y_{j}^{\mathrm{loc}}(m_{k})|^{4}\right]^{1/4}.
\end{align*}
Multiplying both sides by $\prod_{\ell\neq i}|M_\ell|\prod_{k'\neq j}|N_{k'}|$, applying the arithmetic-geometric mean inequality as in the case $R_{ij}<5$ and enlarging the event $\{5\cdot 2^{k}\leq R_{ij}<5\cdot 2^{k+1}\}$ to $\{R_{ij}<5\cdot 2^{k+1}\}$, it would be sufficient to produce a bound on
\begin{align*}
    Ce^{-c2^{3k}}\int_{C(\mathbb{R})^{2n}} \left(\prod_{\ell\neq i}|M_\ell|^{2}\right)K_{m_{k}}(f_{i},g_{i})^{2} \mathbb{E}_{a,b}\left[|X_{i}^{\mathrm{loc}}(m_{k})|^{4}\right]^{1/2}\mathbb{P}(R_{ij}<5\cdot 2^{k+1}\big|\vec f,\vec g)\nu_a(d\vec f)\mu_b(d\vec g)
\end{align*}
as well as the analogous expression with the roles of the two collections of exterior profiles interchanged.

By definition, $m_{k}\varepsilon^{1/3}\leq 1$. Consequently, \cite[Lemma 6.4]{HP24} implies $\mathbb{E}[K_{m_{k}}(f_{i},g_{i})^{16}]\leq C$. Applying H\"older's inequality and the tower property of conditional expectation, the previous expression is bounded above by 
\begin{align*}
    Ce^{-c2^{3k}} \mathbb{E}\left[\prod_{\ell\neq i}|M_\ell|^{16}\right]^{1/8}\mathbb{E}\left[K_{m_{k}}(f_{i},g_{i})^{16}\right]^{1/8} \mathbb{E}\left[|X_{i}^{\mathrm{loc}}(m_{k})|^{4}\right]^{1/2}\mathbb{E}\left[\mathbb{P}(R_{ij}<5\cdot 2^{k+1}\big|\vec f,\vec g)^{4}\right]^{1/4}.
\end{align*}
The first expectation factor is uniformly bounded by H\"older's inequality and the moment bounds on the $M_\ell$ from \cref{r:Mmoments}.  Applying \eqref{e:collisionfourth} to bound the final expectation factor, we obtain an upper bound by 
\begin{align*}
    C 2^{2k}e^{-c2^{3k}}\varepsilon^{2/3}\mathbb{E}\left[|X_{i}^{\mathrm{loc}}(m_{k})|^{4}\right]^{1/2}\leq C 2^{2k}e^{-c2^{3k}}\varepsilon^{4/3}.
\end{align*}
The final inequality is an application of \cref{l:moments}. Summing over $k\geq 0$ yields an upper bound of $C\varepsilon^{4/3}$ on the contribution arising from the third term of \eqref{e:covdecomp}.

Next, we focus on the first term from \eqref{e:covdecomp}. This term vanishes when $5\cdot 2^{k}\geq 2m$, so we restrict to the case that $5\cdot 2^{k}<2m$, and thus $m_{k}=5\cdot 2^{k-1}$. Applying Cauchy-Schwarz, we obtain
\begin{align*}
    \left|\mathrm{Cov}_{a,b}(X_{i}^{\mathrm{loc}}-X_{i}^{\mathrm{loc}}(m_{k}),Y_{j}^{\mathrm{loc}})\right| \leq \mathrm{Var}_{a,b}(X_{i}^{\mathrm{loc}}-X_{i}^{\mathrm{loc}}(m_{k}))^{1/2}\mathrm{Var}_{a,b}(Y_{j}^{\mathrm{loc}})^{1/2}.
\end{align*}
By again applying Cauchy-Schwarz and considering the enlarged event $\{R_{ij}<5\cdot 2^{k+1}\}$, we obtain an upper bound on the contribution of the first term of \eqref{e:covdecomp} by
\begin{multline*}
    \left(\int_{C(\mathbb{R})^{2n}}\left(\prod_{\ell\neq i}|M_\ell|^{2}\right)\mathrm{Var}_{a,b}(X_{i}^{\mathrm{loc}}-X_{i}^{\mathrm{loc}}(m_{k})) \mathbb{P}(R_{ij}<5\cdot 2^{k+1}\big|\vec f,\vec g)\nu_a(d\vec f)\mu_b(d\vec g)\right)^{1/2}
    \\ \cdot \left(\int_{C(\mathbb{R})^{2n}}\left(\prod_{k'\neq j}|N_{k'}|^{2}\right)\mathrm{Var}_{a,b}(Y_{j}^{\mathrm{loc}})\mathbb{P}(R_{ij}<5\cdot 2^{k+1}\big|\vec u,\vec v)\nu_a(d\vec u)\mu_b(d\vec v)\right)^{1/2}.
\end{multline*}
Applying H\"older, \eqref{e:collisionfourth}, and the uniform moment bounds on the $M_\ell$ from \cref{r:Mmoments}, we can conclude that the first factor is bounded by
\begin{align*}
    C 2^{k}\varepsilon^{1/3}\mathbb{E}\left[\mathrm{Var}_{a,b}(X_{i}^{\mathrm{loc}}-X_{i}^{\mathrm{loc}}(m_{k}))^{2}
    \right]^{1/4}.
\end{align*}
Applying the same argument and the analogue of \eqref{e:variancefourth} for $Y_{j}^{\mathrm{loc}}$, the second factor is bounded by $C 2^{k}\varepsilon^{2/3}$. Combining these estimates, the contribution of the first term of \eqref{e:covdecomp} is
bounded by
\begin{align*}
    C 2^{2k}\varepsilon\mathbb{E}\left[\mathrm{Var}_{a,b}(X_{i}^{\mathrm{loc}}-X_{i}^{\mathrm{loc}}(m_{k}))^{2}\right]^{1/4}.
\end{align*}
Since $m_{k}\leq m$, any pair $(z,z')$ satisfying the constraints in the definition of $X_{i}^{\mathrm{loc}}(m_{k})$ also satisfies those for $X_{i}^{\mathrm{loc}}.$ Furthermore, we note that
\begin{align*}
    0\leq X_{i}^{\mathrm{loc}}-X_{i}^{\mathrm{loc}}(m_{k})\leq X_{i}-X_{i}^{\mathrm{loc}}(m_{k}).
\end{align*}
By Jensen's inequality and \eqref{e:localizationfourth},
\begin{align*}
    \mathbb{E}\left[\mathrm{Var}_{a,b}(X_{i}^{\mathrm{loc}}-X_{i}^{\mathrm{loc}}(m_{k}))^{2}\right]^{1/4} &\leq \mathbb{E}\left[|X_{i}-X_{i}^{\mathrm{loc}}(m_{k})|^{4}\right]^{1/4} \leq C\varepsilon^{1/3}e^{-cm_{k}} \leq C'\varepsilon^{1/3}2^{-3k},
\end{align*} 
where the final inequality follows from $m_k=5\cdot2^{k-1}$ and  $e^{-cx}\leq Cx^{-3}$ for $x>0$. Consequently, the contribution of the first term on the event $\{5\cdot 2^{k}\leq R_{ij}<5\cdot 2^{k+1}\}$ is bounded by $C2^{-k}\varepsilon^{4/3}.$

Interchanging the roles of the two collections of exterior profiles and repeating the preceding argument for $Y_{j}$, we can obtain the same bound for the second term of \eqref{e:covdecomp}. Summing over $k\geq 0$, the combined contribution of the first two terms is bounded by $C\varepsilon^{4/3}$. We finish the proof by combining the estimates on the events $\{R_{ij}<5\}$ and $\{R_{ij}\geq 5\}$. 
\end{proof}

\subsection{Proof of the upper bounds}
In this subsection, we combine the estimates from \cref{ss:locdef} and \cref{ss:covloc} to prove the upper bounds in \cref{thm:variance}, \eqref{e:timestrip} and \eqref{e:spacestrip}. We will expand the product in the definition of $F(\vec x,\vec y)$ and group the resulting terms according to the number of factors of the form $X_{i}$ they contain. For each $I\subseteq\llbracket n\rrbracket$, we define
\begin{align*}
    H_{I}:=\left(\prod_{\ell\notin I}M_\ell\right) \left(\prod_{i\in I}X_{i}\right).
\end{align*}
In this notation, expanding the definition of $F(\vec x,\vec y)$, we obtain
\begin{align*}
    F(\vec x,\vec y) =\prod_{i=1}^{n}(M_{i}+X_{i})=\sum_{I\subseteq\llbracket n\rrbracket}H_{I}.
\end{align*} 
For every $I\subseteq\llbracket n\rrbracket$ such that $I\neq\emptyset$, by H\"older's inequality and the moment bounds established in \cref{l:moments}, 
\begin{align}\label{e:HImoment}
    \mathbb{E}[|H_{I}|^{2}] &\leq \prod_{\ell\notin I}\mathbb{E}[|M_\ell|^{2n}]^{1/n}\prod_{i\in I}\mathbb{E}[|X_{i}|^{2n}]^{1/n} \leq C\varepsilon^{2|I|/3},
\end{align}
where the second inequality also uses the uniform moment bounds on the $M_\ell$ from \cref{r:Mmoments}.

With this notation in hand, we turn to the proofs of the upper bounds in \cref{thm:variance}.
\begin{proof}[Proof of \eqref{e:timestrip}.] 
Since $H_\emptyset$ is independent of $\mathcal{F}_{a,b}^{\mathrm{DL}}$, its conditional expectation is deterministic. Applying Cauchy-Schwarz to the sum of the remaining conditional expectation terms, we obtain
\begin{align*}
    \mathrm{Var}\left(\mathbb{E}\left[F(\vec x,\vec y)\big|\mathcal{F}_{a,b}^{\mathrm{DL}}\right]\right) \leq (2^{n}-1)\sum_{\substack{I\subseteq\llbracket n\rrbracket\\ I\neq\emptyset}}\mathrm{Var}\left(\mathbb{E}\left[H_{I}\big|\mathcal{F}_{a,b}^{\mathrm{DL}}\right]\right).
\end{align*}
We begin with $I=\{i\}$, in which case $H_{\{i\}}=X_{i}\prod_{\ell\neq i}M_\ell.$ After conditioning on the landscape outside of the temporal strip, all factors other than $X_{i}$ are deterministic. Applying the covariance representation of \eqref{e:covrep} to $H_{\{i\}}$, we obtain
\begin{align*}
\mathrm{Var}\left( \mathbb{E}\left[H_{\{i\}} \big|\mathcal{F}_{a,b}^{\mathrm{DL}}\right]\right)  &\leq \int_{(C(\mathbb{R})^{n})^{4}} \left(\prod_{\ell\neq i}|M_\ell N_\ell|\right) \left|\mathrm{Cov}_{a,b}(X_{i},Y_{i})\right|  \nu_a^{\otimes 2}(d\vec f,d\vec u) \mu_b^{\otimes 2}(d\vec g,d\vec v).
\end{align*}
It follows from the triangle inequality, \cref{l:dif}, and \cref{l:cov1}, that this expression is bounded by $C\varepsilon^{4/3}.$ Next, we consider the case that $|I|\geq 2$. By Jensen's inequality for conditional expectation and \eqref{e:HImoment},
\begin{align*}
    \mathrm{Var}\left( \mathbb{E}\left[H_{I}\big|\mathcal{F}_{a,b}^{\mathrm{DL}}\right]\right) &\leq \mathbb{E}[|H_{I}|^{2}] \leq C\varepsilon^{2|I|/3} \leq C\varepsilon^{4/3}.
\end{align*}
Combining both estimates and summing over all nonempty subsets of $\llbracket n\rrbracket$ finishes the proof.  
\end{proof}
Next, we establish the \cref{thm:variance} upper bound for $\mathbb{E}[\mathrm{Var}(F(\vec x,\vec y)\big| \mathcal{F}_{0,a}^{\mathrm{DL}}\vee \mathcal{F}_{b,1}^{\mathrm{DL}})]$.

\begin{proof}[Proof of \eqref{e:spacestrip}.] 
Since $H_\emptyset=\prod_{\ell=1}^n M_\ell$ is measurable with respect to $\mathcal{F}_{0,a}^{\mathrm{DL}}\vee \mathcal{F}_{b,1}^{\mathrm{DL}}$,
\begin{align}\label{e:productmoment}
    \mathbb{E}\left[\mathrm{Var}\left( F(\vec x,\vec y)\big| \mathcal{F}_{0,a}^{\mathrm{DL}}\vee\mathcal{F}_{b,1}^{\mathrm{DL}}\right)\right] &\leq \mathbb{E}\left[\bigg|F(\vec x,\vec y)-\prod_{\ell=1}^{n} M_\ell\bigg|^{2}\right]  
    \leq (2^{n}-1)\sum_{\substack{I\subseteq\llbracket n\rrbracket\\ I\neq\emptyset}}\mathbb{E}[|H_{I}|^{2}] \leq C\varepsilon^{2/3}.
\end{align}
The second inequality above follows from Cauchy-Schwarz and the third follows from \eqref{e:HImoment}.
\end{proof}
We will also use the bound on $\mathbb{E}[|F(\vec x,\vec y)-H_\emptyset|^2]$ in \eqref{e:productmoment} in the proof of the matching lower bound.

\section{Proof of the lower bounds}\label{s:lower}
In this section, we prove the lower bounds in \eqref{e:lower1} and \eqref{e:lower2}, which concludes the proof of \cref{thm:variance}. In both proofs, we will use a positive association property for the directed landscape. \cite[Proposition 3.2]{Pu25} proved positive association of the Airy$_{2}$ process. Basu and Bhattacharjee \cite[Remark 2]{BB24} also gave an argument for positive association of the Airy$_2$ process. In the next lemma, we follow their argument to prove the property for the directed landscape.
\begin{lemma} 
\label{l:positiveassociation}
For any $m\in\mathbb{N}$, $p_1,\ldots,p_m\in\mathbb{R}^4_\uparrow,$ and any coordinatewise nondecreasing Borel measurable functions $f,g:\mathbb{R}^{m}\to\mathbb{R}$, we have $\mathrm{Cov}\big( f(\mathcal{L}(p_{1}),\cdots,\mathcal{L}(p_{m})), g(\mathcal{L}(p_{1}),\cdots,\mathcal{L}(p_{m})) \big)\geq0,$ 
\end{lemma} as long as the arguments of the covariance belong to $L^2(\Omega^{\mathrm{DL}})$.
\begin{proof}
\cite[Theorem 1.7]{DV21} proves that the directed landscape arises as a distributional scaling limit of exponential last passage percolation. Since positive association is preserved under convergence in distribution \cite[Property (P5)]{EPW67}, we can reduce to showing finite-dimensional positive association for exponential last passage percolation.

As noted by Basu and Bhattacharjee \cite[Remark 2]{BB24}, the last passage values in exponential last passage percolation are coordinatewise nondecreasing functions of the underlying independent exponential weights. Thus, \cite[Theorem 2.1 and Property (P4)]{EPW67} imply that any finite collection of passage values is positively associated, and this property is preserved under the deterministic centering and positive rescaling involved in the limit to the landscape.

The extension from bounded to square-integrable functions follows by truncation and continuity of covariance under $L^2$ convergence.
\end{proof} 
Having now established this positive association result, we proceed to prove the lower bound of \eqref{e:lower2}. To prove this bound, it would be enough to exhibit a collection of $\vec f,\vec g$ which has uniformly positive probability and on which  $\mathrm{Var}(F(\vec x,\vec y) |\mathcal{F}_{0,a}^{\mathrm{DL}}\vee\mathcal{F}_{b,1}^{\mathrm{DL}} )\geq c\varepsilon^{2/3}.$  In the proof, we identify a collection of $\vec f,\vec g$, which is characterized by the conditions in \eqref{e:lowerproductgood} and which has uniformly positive probability. We then use \cref{l:positiveassociation} to establish the conditional variance lower bound for all such $\vec f,\vec g$.
 
\begin{proof}[Proof of \eqref{e:lower2}]
By independent increments, time stationarity and metric composition of the directed landscape, we note that $(M_i)_{i=1}^{n}\overset{d}{=} \big(\mathcal{L}(0,x_i;1-\varepsilon,y_i)\big)_{i=1}^{n},$ which also implies that, for $i\in\llbracket n\rrbracket$, $M_i \overset{d}{=} (1-\varepsilon)^{1/3}F(0,0)-(1-\varepsilon)^{-1}\ (x_i-y_i)^{2}$.

We consider $\vec f,\vec g$ such that $M_i\geq1$ for every $i\in\llbracket n\rrbracket$. Since $1-\varepsilon\geq2\eta$ and $F(0,0)$ has the GUE Tracy--Widom distribution (which implies that $\mathbb{P}(F(0,0)>r)>0$ for every $r\in\mathbb{R}$, see \cite[Equations (1.12) and (1.17)]{TW94}), each of the events $\{M_i\geq1\}$ has probability bounded away from zero uniformly over $\eta\leq a<b\leq1-\eta$. Consequently, by \cref{l:positiveassociation},
\begin{align*}
    \mathbb{P}(M_{1}\geq 1,\cdots, M_{n}\geq 1) \geq\prod_{i=1}^{n}\mathbb{P}(M_{i}\geq 1)
    \geq c>0.
\end{align*}
Next, we will require that $\mathbb{E}_{a,b}[F(\vec x,\vec y)]-\prod_{i=1}^{n}M_i\leq K\varepsilon^{1/3}$ for some $K>0$, and we will show that we can choose $K>0$ such that both events hold simultaneously with positive probability. Applying Jensen's inequality for conditional expectation as well as \eqref{e:productmoment} and the tower property, we find 
\begin{align*}
    \mathbb{E}\left[\left|\mathbb{E}_{a,b}[F(\vec x,\vec y)]-\prod_{i=1}^{n} M_{i}\right|^{2}\right] &\leq\mathbb{E}\left[\mathbb{E}_{a,b}\left[ \left|F(\vec x,\vec y)-\prod_{i=1}^{n} M_{i}\right|^{2}\right]\right] =\mathbb{E}\left[\left|F(\vec x,\vec y)-\prod_{i=1}^{n} M_{i}\right|^{2}\right]\leq C\varepsilon^{2/3}.
\end{align*}
Thus, by Markov's inequality, for $K>0$, 
\begin{align*}
\mathbb{P}\left( \mathbb{E}_{a,b}[F(\vec x,\vec y)] >\prod_{i=1}^{n} M_{i}+K\varepsilon^{1/3} \right) \leq K^{-2}\varepsilon^{-2/3}\mathbb{E}\left[ \left|\mathbb{E}_{a,b}[F(\vec x,\vec y)] -\prod_{i=1}^{n} M_{i}\right|^{2}\right] \leq CK^{-2}.
\end{align*} 
Therefore, we can choose $K>0$ sufficiently large such that, uniformly over $\eta\leq a<b\leq1-\eta$,
\begin{align}
\label{e:lowerproductgood}
    \mathbb{P}\left( \left\{ M_{1}\geq 1,\cdots,M_{n}\geq 1\right\} \cap \left\{\mathbb{E}_{a,b}[F(\vec x,\vec y)]\leq\prod_{i=1}^{n} M_{i}+K\varepsilon^{1/3}\right\}\right)\geq c>0.
\end{align}
 We consider fixed $\vec f,\vec g$ satisfying the conditions in \eqref{e:lowerproductgood}. We note that the $Z_{i}^*$ are measurable with respect to  $\mathcal{F}^{\mathrm{DL}}_{0,a}\vee \mathcal{F}^{\mathrm{DL}}_{b,1}$. We can apply \cref{l:positiveassociation} in combination with the scaling and spatial stationarity properties of the directed landscape to conclude that
\begin{align*}
&\mathbb{P}\left( \mathcal{L}(a,Z_{1}^*;b,Z_{1}^*) \geq(K+1)\varepsilon^{1/3}, \cdots, \mathcal{L}(a,Z_n^*;b,Z_n^*) \geq(K+1)\varepsilon^{1/3}  \big|\vec f,\vec g \right) \geq\mathbb{P}(F(0,0)\geq K+1)^{n}>0. 
\end{align*} 
On the event we have just considered, we note that, for every $1\leq i\leq n$,
\begin{align*}
    F(x_{i},y_{i}) &\geq M_{i}+\mathcal{L}(a,Z_{i}^*;b,Z_{i}^*) \geq M_{i}+(K+1)\varepsilon^{1/3}.
\end{align*}
Since $M_i\geq1$ for every $i\in\llbracket n\rrbracket$,
we obtain
\begin{align*}
    F(\vec x,\vec y) &\geq\prod_{i=1}^{n} \left(M_i+(K+1)\varepsilon^{1/3}\right) \geq\prod_{i=1}^{n}M_i+(K+1)\varepsilon^{1/3} \geq\mathbb{E}_{a,b}[F(\vec x,\vec y)] +\varepsilon^{1/3},
\end{align*}
where the last inequality follows from \eqref{e:lowerproductgood}. 
Thus, on the event in \eqref{e:lowerproductgood}, 
\begin{align*}
\mathrm{Var}_{a,b}(F(\vec x,\vec y)) &\geq\varepsilon^{2/3} \mathbb{P}\left( F(\vec x,\vec y)-\mathbb{E}_{a,b}[F(\vec x,\vec y)] \geq\varepsilon^{1/3} \big|\vec f,\vec g \right) \geq c\varepsilon^{2/3}.
\end{align*}
 Taking expectations over $\vec f, \vec g$ and applying \eqref{e:lowerproductgood}, we obtain
\begin{align*}
    \mathbb{E}\left[\mathrm{Var}_{a,b}(F(\vec x,\vec y))\right] &\geq c\varepsilon^{2/3} \mathbb{P}\left(\left\{ M_{1}\geq 1,\cdots,M_{n}\geq 1\right\} \cap \left\{\mathbb{E}_{a,b}[F(\vec x,\vec y)]\leq\prod_{i=1}^{n} M_{i}+K\varepsilon^{1/3}\right\}\right) \geq c'\varepsilon^{2/3},
\end{align*}
which finishes the proof.
\end{proof}
Next, we will prove the lower bound which appears in \eqref{e:lower1}.  The additional difficulty compared to the preceding argument is to find an event in $\mathcal{F}_{a,b}^{\mathrm{DL}}$ on which $F(0,0)-M_{1}\geq (K+1)\varepsilon^{1/3}$ for some $K>0$ simultaneously for a collection of candidate $f_1,g_1$. 

By metric composition and the definition of $Z_{1}^{*}$, whenever $Z_1^*$ lies in an interval $J$, it implies that $F(0,0)-M_1\geq\mathcal{L}(a,Z_1^*;b,Z_1^*) \geq\inf_{z\in J}\mathcal{L}(a,z;b,z).$ We decompose the conditional expectation $\mathbb{E}[X_1 | \mathcal{F}_{a,b}^{\mathrm{DL}}]$ according to the location of $Z_1^*$ associated to $f_{1},g_{1}$. Each term will be a nondecreasing functional of $\mathcal{L}(a,z;b,z')$, so we will use \cref{l:positiveassociation} to produce a lower bound on the variance of the conditional expectation.

\begin{proof}[Proof of \eqref{e:lower1}]
We specialize to $n=1$ and $x_{1}=y_{1}=0$. We continue to use $Z_{1}^*$ to denote the maximizer of $f_{1}+g_{1}$. We begin by showing that, with positive probability, $Z_1^*$ lies in a fixed compact interval. Since $f_{1}$ and $g_{1}$ are independent parabolic Airy processes of scales $a$ and $1-b$,  \cite[Lemma 9.5]{dov} implies that there exists $R<\infty$ such that, uniformly over $0<a<b<1$,
\begin{align}
\label{e:lowertightness}
    \mathbb{P}(|Z_{1}^*|\leq R)\geq 3/4.
\end{align}
Next, we impose a second restriction on $f_1,g_1$, namely that $\mathbb{E}_{a,b}[|X_1|]\leq K\varepsilon^{1/3}$ for some $K>0$. This ensures that whenever $X_1\geq(K+1)\varepsilon^{1/3}$, we have $X_1-\mathbb{E}_{a,b}[X_1]\geq\varepsilon^{1/3}.$  \cref{l:moments} implies $\mathbb{E}\left[\mathbb{E}_{a,b}[|X_{1}|]\right] =\mathbb{E}[|X_{1}|]\leq C\varepsilon^{1/3}.$ 
By Markov's inequality, 
\begin{align*}
\mathbb{P}\left(\mathbb{E}_{a,b}[|X_{1}|]>K\varepsilon^{1/3} \right) \leq K^{-1}\varepsilon^{-1/3}\mathbb{E}[\mathbb{E}_{a,b}[|X_{1}|]] \leq CK^{-1}.
\end{align*}
Combining this with \eqref{e:lowertightness}, we see that for all $K\geq4C$
\begin{align*}
&\mathbb{P}\left( \left\{|Z_{1}^*|\leq R\right\}\cap\left\{\mathbb{E}_{a,b}[|X_{1}|]\leq K\varepsilon^{1/3} \right\}\right) \geq 1/2.
\end{align*}
Whenever $Z_1^*\in J$, it follows that $X_1\geq\inf_{z\in J}\mathcal{L}(a,z;b,z)$. Next, we will show that the event that $\inf_{z\in J}\mathcal{L}(a,z;b,z) \geq(K+1)\varepsilon^{1/3}$ has probability bounded away from zero if $J$ has length at most $\delta\varepsilon^{2/3}$, for some $\delta>0$.

By continuity of the directed landscape, and the fact that $\mathbb{P}(F(0,0)>K+1)>0$, we can  choose $\delta>0$ sufficiently small that
\begin{align*}
   \mathbb{P}\left(
    \inf_{z\in[0,\delta]}
    \mathcal{L}(0,z;1,z)\geq K+1
    \right)>0.
\end{align*}
By the scaling property and spatial stationarity of the landscape, we conclude that for any interval $J$ of length at most $\delta\varepsilon^{2/3}$, 
\begin{align}
\label{e:lowerhighevent}
    \mathbb{P}\left(\inf_{z\in J}\mathcal{L}(a,z;b,z)\geq(K+1)\varepsilon^{1/3}\right)\geq \mathbb{P}\left(\inf_{z\in[0,\delta]}\mathcal{L}(0,z;1,z)\geq K+1\right)>0.
\end{align}

We therefore partition $[-R,R]$ into disjoint intervals $J_{1},\ldots,J_N$ each of length at most $\delta\varepsilon^{2/3}$, with $N\leq C_\delta\varepsilon^{-2/3}$. For $j\in \llbracket N\rrbracket$, we define
\begin{align*}
    A_{j}=\left\{Z_{1}^*\in J_{j}\right\}\cap \left\{\mathbb{E}_{a,b}[|X_{1}|]\leq K\varepsilon^{1/3}\right\}, & & A_0: = \left(\bigcup_{j=1}^{N}A_{j}\right)^{c}.
\end{align*} Since the $J_{j}$ are disjoint, 
\begin{align}
\label{e:lowermass}
    \sum_{j=1}^{N}\mathbb{P}(A_{j}) =\mathbb{P}\left(\left\{|Z_{1}^*|\leq R\right\} \cap \left\{\mathbb{E}_{a,b}[|X_{1}|]\leq K\varepsilon^{1/3}\right\}\right)\geq 1/2.
\end{align}
For $0\leq j\leq N$, define $D_{j}:=\mathbb{E}\left[X_{1}\mathbf 1_{A_{j}}\big|\mathcal{F}^{\mathrm{DL}}_{a,b}\right] -\mathbb{E}[X_{1}\mathbf 1_{A_{j}}].$ Using the fact that $M_{1}$ is independent of the landscape on the temporal strip, under this definition we have
\begin{align*}
    \sum_{j=0}^{N} D_{j} &=\mathbb{E}[X_{1}\big| \mathcal{F}^{\mathrm{DL}}_{a,b}]-\mathbb{E}[X_{1}] =\mathbb{E}[F(0,0)\big|\mathcal{F}^{\mathrm{DL}}_{a,b}]-\mathbb{E}[F(0,0)].
\end{align*}
To finish the proof of \eqref{e:lower1}, we need to show that  $\mathrm{Var}\left(\sum_{j=0}^{N}D_j\right) \geq c\varepsilon^{4/3}.$ For fixed $f_1,g_1$, it follows directly from the definition that $X_1$ is nondecreasing in the last passage values $\mathcal{L}(a,z;b,z')$. This also implies that $D_j$ is nondecreasing. However, in order to apply \cref{l:positiveassociation}, it is sufficient to approximate $D_j$ in $L^{2}$ by square-integrable nondecreasing functions of finitely many last passage times.

To approximate $D_{j}$, we consider an enumeration of the elements of $\mathbb{Q}^2$, beginning with $(0,0)$. In the definition of each $D_j$, we replace $X_1$ by the maximum of $f_1(z)+\mathcal{L}(a,z;b,z')+g_1(z')-M_1$ over the first $m$ pairs $(z,z')$ in this enumeration. The resulting approximations to the $D_j$ are nondecreasing functions of finitely many passage values and hence are positively associated by \cref{l:positiveassociation}.

The maximum over the first $m$ pairs in this enumeration converges almost surely to $X_1$ as $m\to\infty$ (by the continuity of $f_1,g_1$ and the directed landscape). The terms of this sequence are also bounded above and below by $X_{1}$ and $f_1(0)+\mathcal{L}(a,0;b,0)+g_1(0)-M_1$, respectively. Thus, by dominated convergence, the sequence converges to $X_1$ in $L^2$. 

We obtain $D_j$ from $X_1$ by multiplying by $\mathbf 1_{A_j}$, taking the conditional expectation, and centering the expression. Each of these operations preserves $L^2$ convergence. Thus, the approximations of $D_j$ associated to terms of our sequence converge to $D_j$ in $L^2$. Since covariance is continuous under $L^2$ convergence and the approximations have nonnegative covariances, we conclude that $\mathrm{Cov}(D_j,D_k)\geq0$ for all $0\leq j,k\leq N$.

It follows that
\begin{align}
\label{e:lowerassociation}
    \mathrm{Var}\left(\mathbb{E}[F(0,0)\big|\mathcal{F}^{\mathrm{DL}}_{a,b}]\right) &= \mathrm{Var}\left(\sum_{j=0}^{N} D_{j}\right)=\sum_{j=0}^{N}\mathrm{Var}(D_{j}) +2\sum_{0\leq j<k\leq N}\mathrm{Cov}(D_{j},D_{k}) \geq\sum_{j=1}^{N}\mathbb{E}[D_{j}^{2}]. 
\end{align} 
Since $A_j$ is determined by $f_1,g_1$, independence and the tower property of conditional expectation imply that $D_j=\mathbb{E}\left[\big(X_1-\mathbb{E}_{a,b}[X_1]\big)\mathbf 1_{A_j} |  \mathcal{F}_{a,b}^{\mathrm{DL}}\right].$ Whenever $A_j$ occurs, the bound $\inf_{z\in J_j}\mathcal{L}(a,z;b,z) \geq(K+1)\varepsilon^{1/3}$ implies that
\begin{align*}
    X_1-\mathbb{E}_{a,b}[X_1] &\geq\mathcal{L}(a,Z_1^*;b,Z_1^*) -\mathbb{E}_{a,b}[|X_1|] \geq(K+1)\varepsilon^{1/3} -K\varepsilon^{1/3} =\varepsilon^{1/3}.
\end{align*}
Multiplying by $\mathbf 1_{A_j}$ and conditioning on $\mathcal{F}_{a,b}^{\mathrm{DL}}$, the condition $\inf_{z\in J_j}\mathcal{L}(a,z;b,z) \geq(K+1)\varepsilon^{1/3}$ implies  $D_j\geq\varepsilon^{1/3}\mathbb{P}(A_j)$. Thus, \eqref{e:lowerhighevent} implies $ \mathbb{E}[D_j^2]\geq c\varepsilon^{2/3}\mathbb{P}(A_j)^2.$ Combining this with \eqref{e:lowerassociation},
we obtain
\begin{align*}
    \mathrm{Var}\left(\mathbb{E}[F(0,0)|\mathcal{F}_{a,b}^{\mathrm{DL}}]\right)\geq c\varepsilon^{2/3}\sum_{j=1}^{N}\mathbb{P}(A_j)^2.
\end{align*}
By Cauchy--Schwarz and \eqref{e:lowermass},
\begin{align*}
    \sum_{j=1}^{N}\mathbb{P}(A_{j})^{2} \geq\frac{1}{N}\left(\sum_{j=1}^{N}\mathbb{P}(A_{j}) \right)^{2} \geq c\varepsilon^{2/3},
\end{align*}
where, in the second inequality, we used the fact that $N\leq C_\delta\varepsilon^{-2/3}$. This completes the proof.
\end{proof}

\appendix

\section{Improving the earlier approach}
\label[appendix]{a:opt}
The main place where the proof of the variance bound in \cite[Theorem 6.7]{HP24} loses optimality is in \cite[Proposition 6.3]{HP24}. In this appendix, we show how that proposition can be improved. We state the new result as \cref{prop:strengthened}. 

 Let $\mathcal{P}_{1}$ denote the
parabolic Airy$_{2}$ process. An Airy process of scale $s>0$ centered at $y\in\mathbb{R}$ is the process over all $x\in \mathbb{R}$ given by
\begin{align*}
 \mathcal{A}_{y}^{s}(x) :=s^{1/3}\mathcal{P}_{1} \left(s^{-2/3}(x-y)\right).
\end{align*}
We set $f,g\in C(\mathbb{R})$ to be functions which tend to $-\infty$ as $|z|\to\infty$ and have unique maximizers $z_{\max}^{f}$ and $z_{\max}^{g}$, respectively. For $\varepsilon>0$,
define
\begin{align*}
\Gamma(f,g;\varepsilon):=\inf\left\{|z-z'|:|f(z)-f(z_{\max}^{f})|<\varepsilon, |g(z')-g(z_{\max}^{g})|<\varepsilon\right\}.
\end{align*}
\begin{proposition}
\label{prop:strengthened}
Fix $\eta\in(0,1)$ and $x,y,u,v\in\mathbb{R}$. For independent Airy processes $\mathcal{A}_{x}^{t}$, $\widetilde{\mathcal{A}_{y}^{s}}$, $\overline{\mathcal{A}_{u}^{a}}$, $\widehat{\mathcal{A}_{v}^{b}}$, of scales $t,s,a,b\in [\eta,1]$ and centers $x,y,u,v$, respectively, there exists $C:=C(\eta,x,y,u,v)\in (0,\infty)$ such that for every   $\varepsilon\in (0,1],$
\begin{align*}
 \sup_{\eta\leq s,t,a,b\leq1}\mathbb{P} \left(\Gamma\left(\mathcal{A}_{x}^{t}+\widetilde{\mathcal{A}_{y}^{s}},\overline{\mathcal{A}_{u}^{a}}+\widehat{\mathcal{A}_{v}^{b}};\varepsilon^{1/3}\right)\leq\varepsilon^{2/3}\right)\leq C\varepsilon^{2/3}.
\end{align*}
\end{proposition}
The maximizers of both sums of Airy processes are almost surely unique, see \cite[Lemma 9.5]{dov}.
\begin{remark}
Using \cref{prop:strengthened} in place of \cite[Proposition 6.3]{HP24} in the proof of \cite[Theorem 6.7]{HP24} yields an upper bound for \eqref{e:timestrip} with exponent $4/3-\delta$ for $\delta>0$.
\end{remark}

To prove \cref{prop:strengthened}, we will rely on the Brownian comparison of \cite[Corollary 1.3]{duncan2} and bounds on a related event for Brownian motion. We will need an auxiliary lemma.

Let $W_{1},W_{2}$ be independent standard Brownian motions on $[0,5]$, started at zero. For $i\in\{1,2\}$ and $\mu_{i}\in\mathbb{R}$, define 
\begin{align}\label{e:brownians}
 B_{i}(z):=2W_{i}(z)+\mu_{i} z, & & M_{i}:=\max_{z\in[0,5]}B_{i}(z).
\end{align}
Thus $B_{i}$ has diffusion rate $4$ and drift $\mu_{i}$.

The next lemma tells us that pairs of independent Brownian motions (with drift) are unlikely to achieve near maximizers in the same short spatial interval. 
\begin{lemma}
\label{lem:brownianinteriorcollision} There exist universal constants $C,c>0$ such that, for every $\mu_{1},\mu_{2}\in\mathbb{R}$ and $0<h,r\leq1$,
\begin{align*}
 \mathbb{P}\left(\exists z_{1},z_{2}\in[1,4]: M_{1}-B_{1}(z_{1})\leq h, M_{2}-B_{2}(z_{2})\leq h, |z_{1}-z_{2}|\leq r \right) \leq C(h^{2}+r)e^{-c(\mu_{1}^{2}+\mu_{2}^{2})}.
\end{align*} 
\end{lemma}
\begin{proof} We fix an interval $J=[a,a+\ell]\subseteq[1,4]$, with $0<\ell\leq 1$, and write $M_{J,i}:=\max_{z\in J}B_{i}(z)$. Without loss of generality (for instance, by imposing a time reversal, replacing $B_{i}(z)$ by $B_{i}(5-z)-B_{i}(5)$ and the interval $J$ by a similarly reflected interval), we assume that $\mu_{i}\geq 0$. For $z\in J$, we define
\begin{align*}
    X_{i}(z):=B_{i}(z)-B_{i}(a), & & X_{J,i}:=\max_{z\in J}X_{i}(z).
\end{align*}
Since $a\geq 1$ and $5-a-\ell\geq 1$, and by independence of disjoint increments and a time reversal, we see that
\begin{multline}\label{e:firstsecond}
    \mathbb{P}\left(M_i-M_{J,i}\leq h \big| X_i(z),z\in J\right) \leq \mathbb{P}\left( \max_{z\in[0,1]}(2W_i(z)-\mu_i z) \leq h+X_{J,i}\big| X_i(z),z\in J\right)
    \\ \cdot\mathbb{P}\left( \max_{z\in[0,1]}(2W_i(z)+\mu_i z) \leq h+X_{J,i}-X_i(a+\ell) \big| X_i(z),z\in J\right).
\end{multline}
We start with the first factor on the right-hand side above. Since Brownian increments after a fixed time are independent from the path preceding that time, $(W_i(z))_{z\in[0,1]}$ is independent of $(X_i(z))_{z\in J}$. Therefore, if $A$ is a $\sigma(X_i(z):z\in J)$-measurable random variable, we can write
\begin{align*}
    \mathbb{P}\left(\max_{z\in[0,1]}(2W_i(z)\pm\mu_i z)\leq A \big| X_i(z),z\in J\right) & =\mathbb{P}\left(\max_{z\in[0,1]}(2W_i(z)\pm\mu_i z)\leq x\right)\bigg|_{x=A}.
\end{align*}
    By Girsanov's theorem and the reflection principle, for every $x\geq0$,
\begin{align*}
    \mathbb{P}\left(\max_{z\in[0,1]}(2W_i(z)-\mu_i z)\leq x\right) & = \mathbb{E}\left[e^{-\mu_i W_i(1)/2-\mu_i^2/8}\mathbf 1_{\{\max_{z\in[0,1]}W_i(z)\leq x/2\}}\right] \\ & =\Phi\left(\frac{x+\mu_i}{2}\right)-e^{-\mu_i x/2}\Phi\left(\frac{\mu_i-x}{2}\right)
    \leq C(1+\mu_i)x,
\end{align*}
where $\Phi$ denotes the standard normal distribution function. The inequality follows from the inequality $1-e^{-y}\leq y$ for $y\geq0$. Thus, the first factor of \eqref{e:firstsecond} is bounded by $C(1+\mu_i)(h+X_{J,i}).$
    
Similarly, by Girsanov's theorem and the reflection principle, for every $x\geq0$,
\begin{align*}
    \mathbb{P}\left(\max_{z\in[0,1]}(2W_i(z)+\mu_i z)\leq x\right) & =\mathbb{E}\left[e^{\mu_i W_i(1)/2-\mu_i^2/8}\mathbf 1_{\{\max_{z\in[0,1]}W_i(z)\leq x/2\}}\right] 
    \\ & =\Phi\left(\frac{x-\mu_i}{2}\right)-e^{\mu_i x/2}\Phi\left(\frac{-x-\mu_i}{2}\right) \leq Cx\left(e^{-\mu_i^2/16}
    +\mathbf 1_{\{x>\mu_i/4\}}\right).
\end{align*}
Therefore, the second factor of \eqref{e:firstsecond} is bounded above by
\begin{align*}
    C(h+X_{J,i}-X_i(a+\ell))\left(e^{-\mu_i^2/16}+\mathbf 1_{\{h+X_{J,i}-X_i(a+\ell)>\mu_i/4\}}\right).
\end{align*} 
By the reflection principle, Brownian scaling and time reversal, both $X_{J,i}-\mu_i\ell$ and $X_{J,i}-X_i(a+\ell)$ are stochastically dominated by $2\sqrt{\ell}|W_i(1)|$. Since $h,\ell\leq1$,
\begin{align*}
    \mathbb{P}(h+X_{J,i}-X_i(a+\ell)>\mu_i/4) \leq Ce^{-c\mu_i^2}.
\end{align*} Thus, using H\"older's inequality, we obtain
\begin{align}
    \mathbb{P}\left(M_{i}-M_{J,i}\leq h\right) = \mathbb{E}\left[\mathbb{P}\left(M_{i}-M_{J,i}\leq h\big| X_{i}(z), z\in J\right)\right] 
    & \leq  C(1+\mu_i)(h+\mu_i\ell+\sqrt{\ell}) (h+\sqrt{\ell})e^{-c\mu_i^2} \nonumber 
    \\ & \leq C'(h^{2}+\ell)e^{-c'\mu_{i}^{2}} \label{e:onebound}
\end{align}
We define the notation $N:=\left\lceil c_{0}/(h^{2}+r)\right\rceil$ and $\ell:=3/N$  where $c_{0}>0$ is a sufficiently large constant such that $\ell\leq 1$ and $\ell\asymp h^{2}+r$. Then, we cover $[1,4]$ by intervals $J_{j}:=[1+(j-1)\ell,1+j\ell]$ for $j\in\llbracket N\rrbracket$. From this, we obtain the bound
\begin{multline*}
    \mathbb{P}\left(\exists z_{1},z_{2}\in[1,4]:M_{1}-B_{1}(z_{1})\leq h, M_{2}-B_{2}(z_{2})\leq h,|z_{1}-z_{2}|\leq r\right)
    \\ \leq \sum_{\substack{j,k\in\llbracket N\rrbracket
    \\ \mathrm{dist}(J_{j},J_{k})\leq r}} \mathbb{P}\left(M_{1}-M_{J_{j},1}\leq h\right)\mathbb{P}\left(M_{2}-M_{J_{k},2}\leq h\right),
\end{multline*} 
we need a maximum of $2\lfloor r/\ell\rfloor+3$ terms for each $j$. Thus applying \eqref{e:onebound}, the expression above is bounded by 
    \begin{align*}
    \leq C(3\ell^{-1}+1)(h^2+\ell)^2e^{-c(\mu_1^2+\mu_2^2)} \leq C'(h^2+r)e^{-c(\mu_1^2+\mu_2^2)},
\end{align*}
where we used that $\ell\asymp h^2+r$.
\end{proof}

Using \cref{lem:brownianinteriorcollision}, we can now prove \cref{prop:strengthened}. 
\begin{proof}[Proof of \cref{prop:strengthened}]
 
Fix $0<h,r\leq 1.$ We consider intervals of the form $[k,k+5]$ for $k\in\mathbb{Z}$. For $k\in\mathbb{Z}$ and $z\in[0,5],$ we define 
\begin{align*}
\mathcal{U}_{1,k}(z) & :=\mathcal{A}_{x}^{t}(k+z)-\mathcal{A}_{x}^{t}(k)+\widetilde{\mathcal{A}_{y}^{s}}(k+z)-\widetilde{\mathcal{A}_{y}^{s}}(k), \\ \mathcal{U}_{2,k}(z) & :=\overline{\mathcal{A}_{u}^{a}}(k+z)-\overline{\mathcal{A}_{u}^{a}}(k)+\widehat{\mathcal{A}_{v}^{b}}(k+z)-\widehat{\mathcal{A}_{v}^{b}}(k).
\end{align*} In this notation, we note that
\begin{align*}
    \max_{z\in[0,5]}\left(\mathcal{U}_{1,k}(z)\right) - \mathcal{U}_{1,k}(z_{1}) & =\max_{z\in[k,k+5]}\left(\mathcal{A}_{x}^{t}(z)+\widetilde{\mathcal{A}_{y}^{s}}(z)\right)-\mathcal{A}_{x}^{t}(k+z_{1})-\widetilde{\mathcal{A}_{y}^{s}}(k+z_{1}) \\ \max_{z\in[0,5]}\left(\mathcal{U}_{2,k}(z)\right) - \mathcal{U}_{2,k}(z_{2}) & = \max_{z\in[k,k+5]}\left(\overline{\mathcal{A}_{u}^{a}}(z) +\widehat{\mathcal{A}_{v}^{b}}(z)\right)-\overline{\mathcal{A}_{u}^{a}}(k+z_{2}) -\widehat{\mathcal{A}_{v}^{b}}(k+z_{2}).
\end{align*} Suppressing the dependence on the scale and centering, we define the event
\begin{align*}
    E_{k}(h,r):=\left\{\exists z_{1},z_{2}\in[1,4]:\max_{z\in[0,5]}\left(\mathcal{U}_{1,k}(z)\right) - \mathcal{U}_{1,k}(z_{1})\leq h,\max_{z\in[0,5]}\left(\mathcal{U}_{2,k}(z)\right) - \mathcal{U}_{2,k}(z_{2})\leq h, |z_{1}-z_{2}|\leq r\right\}.
\end{align*} We can express $\mathcal{U}_{1,k},\mathcal{U}_{2,k}$ in terms of parabolic Airy$_{2}$ processes by writing
\begin{align*}
    \mathcal{U}_{1,k}(z)  
& \overset{d}{=} t^{1/3}\left(\mathcal{P}_{1}(t^{-2/3}z)  - \mathcal{P}_{1}(0)\right) + s^{1/3}\left(\widetilde{\mathcal{P}_{1}}(s^{-2/3}z)-\widetilde{\mathcal{P}_{1}}(0)\right)-2\left(\frac{k-x}{t}+\frac{k-y}{s}\right)z,
\\ \mathcal{U}_{2,k}(z) & \overset{d}{=} a^{1/3}\left(\overline{\mathcal{P}}_{1}(a^{-2/3}z)  - \overline{\mathcal{P}}_{1}(0)\right) + b^{1/3}\left(\widehat{\mathcal{P}_{1}}(b^{-2/3}z)-\widehat{\mathcal{P}_{1}}(0)\right)-2\left(\frac{k-u}{a}+\frac{k-v}{b}\right)z,
\end{align*} where $\mathcal{P}_{1},\widetilde{\mathcal{P}_{1}},\overline{\mathcal{P}_{1}},\widehat{\mathcal{P}_{1}}$ are independent parabolic Airy$_{2}$ processes. 

Therefore, under the assumption that $t,s,a,b\in[\eta,1]$, we can apply \cite[Corollary 1.3]{duncan2} with $T=5\eta^{-2/3}$ to see that  
\begin{align*}
    \mathbb{P}\left(E_{k}(h,r)\right) & \leq C_{\eta}\mathbb{P}\left(\exists z_{1},z_{2}\in[1,4]: M_{1,k}-B_{1,k}(z_{1})\leq h, M_{2,k}-B_{2,k}(z_{2})\leq h, |z_{1}-z_{2}|\leq r \right)
    \\ & \leq C_\eta(h^2+r) e^{-c(\mu_{1,k}^2+\mu_{2,k}^2)},
\end{align*} for $C_{\eta}>0$ depending only on $\eta$ and for $M_{1,k},M_{2,k},B_{1,k},B_{2,k}$ defined as in \eqref{e:brownians} with drifts 
\begin{align*}
    \mu_{1,k}=-2\left(\frac{k-x}{t}+\frac{k-y}{s}\right), & & \mu_{2,k}=-2\left(\frac{k-u}{a}+\frac{k-v}{b}\right)
\end{align*}
Finally, we note that 
\begin{align*}
    \mathbb{P}\left(\Gamma\left(\mathcal{A}_{x}^{t}+\widetilde{\mathcal{A}_{y}^{s}},\overline{\mathcal{A}_{u}^{a}}+\widehat{\mathcal{A}_{v}^{b}};h\right)\leq r\right) & \leq \sum_{k\in\mathbb{Z}} \mathbb{P}\left(E_{k}(h,r)\right)  \leq C_\eta(h^2+r) \sum_{k\in\mathbb{Z}} e^{-c(\mu_{1,k}^2+\mu_{2,k}^2)} \leq C_{\eta}'(h^{2}+r).
\end{align*} To finish the proof, we simply set $h=\varepsilon^{1/3},r=\varepsilon^{2/3}$. 
\end{proof}
\section{Proofs of \cref{l:profileincrement}}\label[appendix]{a:technical}
In this appendix, we prove \cref{l:profileincrement}, which is used in the proof of \cref{l:localization}.
 \begin{proof}[Proof of \cref{l:profileincrement}] We will prove a corresponding result for Brownian motion and then use the Brownian comparison result \cite[Corollary 1.3]{duncan2}. 
   
Let $W_{1},W_{2}$ be independent standard Brownian motions on $[0,3]$, and define $B_{i}(z):=\sqrt{2}W_{i}(z)$ for $i\in\{1,2\}$. We also define $T:=\mathrm{argmax}_{z\in[0,3]}(B_{1}(z)+B_{2}(z))$. 

We define the notation $U(z):=(B_{1}(z)+B_{2}(z))/2$ and $V(z):=(B_{1}(z)-B_{2}(z))/2,$ so that these two processes are independent standard Brownian motions. Let $R$ be a two-sided Bessel-$3$ process independent of $U$. By \cite[Theorem 2.15]{dsv22} and Brownian scaling, the law of \begin{align*}
    U(T)-U(T+z), & & z\in[-T,3-T],
\end{align*} is absolutely continuous with respect to the law of $R$ restricted to the same random interval, with Radon--Nikodym derivative in $L^{2}$.

Therefore, by Cauchy-Schwarz,
\begin{align*}
    \mathbb{P}\left(\sup_{\substack{z\in[0,3]\\|z-T|\leq h}}|U(z)-U(T)|>s\sqrt{h}/2\right) \leq C\mathbb{P}\left(\sup_{|z|\leq h}R(z)>s\sqrt{h}/2\right)^{1/2}\leq Ce^{-cs^{2}},
\end{align*}
where the last inequality follows by using the representation of the Bessel$-3$ process as the norm of a three-dimensional two-sided Brownian motion. We apply the reflection principle in each coordinate. 

Since $V$ is independent of $T$, the reflection principle immediately implies the analogous bound for $V(z)$.  Since $B_{2}=U-V$, this implies
\begin{align*}
    \mathbb{P}\left(\sup_{\substack{z\in[0,3]\\|z-T|\leq h}}|B_{2}(z)-B_{2}(T)|>s\sqrt{h}\right)\leq Ce^{-cs^{2}}.
\end{align*}

Having established our result for Brownian profiles, we will now consider $g_{i}^{b}(z)$ as in the lemma. For $k\in\mathbb{Z}$, we define the event
\begin{align*}
    E_{k}(s):=\left\{Z_{i}'\in[k,k+1],\sup_{|z-Z_{i}'|\leq h}|g_{i}^{b}(z)-g_{i}^{b}(Z_{i}')|>s\sqrt{h}\right\}.
\end{align*}
On the event $\{Z_{i}'\in[k,k+1]\}$, $Z_{i}'$ is also the maximizer of $\mathcal{L}(0,x_{i};b,\cdot)+g_{i}^{b}(\cdot)$ on $[k-1,k+2]$. Moreover, since $h\leq 1$, the interval $[Z_{i}'-h,Z_{i}'+h]$ is contained in $[k-1,k+2]$.

We will translate $[k-1,k+2]$ to $[0,3]$ and recenter each profile by its value at $k-1$. We note that 
\begin{align*}
    \mathcal{L}(0,x_i;b,k-1+z)-\mathcal{L}(0,x_i;b,k-1) & \overset{d}{=} b^{1/3}\left(\mathcal{P}_1(b^{-2/3}z)-\mathcal{P}_1(0)\right)
    - 2b^{-1}(k-1-x_i)z.
\end{align*}
Similarly, 
\begin{align*}
    g_i^b(k-1+z)-g_i^b(k-1) & \overset{d}{=} (1-b)^{1/3}\left( \widetilde{\mathcal{P}}_1((1-b)^{-2/3}z) -\widetilde{\mathcal{P}}_1(0)\right) - 2(1-b)^{-1}(k-1-y_i) z,
\end{align*}
where $\widetilde{\mathcal{P}}_1$ and $\mathcal{P}_1$ are independent. We apply \cite[Corollary 1.3]{duncan2} with $T=3\eta^{-2/3}$ in each case. We can bound the probability of events in the former case in terms of the probability of the same events for two independent Brownian motions with rate of diffusion $2$ and with drifts
\begin{align*}
    \mu_{1,k}=-\frac{2(k-1-x_{i})}{b}, & & \mu_{2,k}=-\frac{2(k-1-y_{i})}{1-b}.
\end{align*}

We use Girsanov's theorem to instead study a pair of Brownian motions without drift, picking up a Radon-Nikodym derivative factor which has $L^{2}$ norm $\exp\left(\frac{3}{4}(\mu_{1,k}^{2}+\mu_{2,k}^{2})\right) \leq Ce^{Ck^{2}}.$ Applying Cauchy--Schwarz, we find 
\begin{align*}
    \mathbb{P}(E_{k}(s)) \leq Ce^{Ck^{2}}\mathbb{P}\left(\sup_{\substack{z\in[0,3]\\|z-T|\leq h}}|B_{2}(z)-B_{2}(T)|>s\sqrt{h}\right)^{1/2} \leq Ce^{Ck^{2}-cs^{2}}.
\end{align*}
On the other hand, since $Z_{i}'$ is the location at time $b$ of the geodesic from $(0,x_{i})$ to $(1,y_{i})$, spatial and skew stationarity and \cite[Corollary 2.14]{dsv22} imply that
\begin{align*}
    \mathbb{P}(E_{k}(s))\leq\mathbb{P}(Z_{i}'\in[k,k+1])\leq Ce^{-c|k|^{3}}.
\end{align*}Therefore, taking the geometric mean of the previous two bounds,
\begin{align*}
    &\mathbb{P}\left(\sup_{|z-Z_{i}'|\leq h}|g_{i}^{b}(z)-g_{i}^{b}(Z_{i}')|>s\sqrt{h}\right) \leq Ce^{-cs^{2}}\sum_{k\in\mathbb{Z}}e^{Ck^{2}-c|k|^{3}}\leq Ce^{-cs^{2}}.
\end{align*}
\end{proof}

\bibliographystyle{amsplain0}
\bibliography{bib.bib}
\end{document}